\documentclass[a4paper,11pt]{amsart}
\pdfoutput=1 % enforce pdf
\usepackage[utf8]{inputenc}
\usepackage[T1]{fontenc}
\usepackage{textcomp}
\usepackage{verbatim}

\usepackage[bbgreekl]{mathbbol}

\usepackage{amsfonts,amssymb}
\usepackage{amsthm,amsmath,amsfonts,mathtools}
\usepackage{xspace}
\usepackage{listings}% http://ctan.org/pkg/listings
\usepackage{paralist}
\usepackage{graphicx}
\usepackage{bbm}
\usepackage{color}
\usepackage{cprotect}
\usepackage{xcolor}
\definecolor{darkred}{RGB}{160,0,0}
\definecolor{darkblue}{RGB}{0,0,160}
\definecolor{darkgreen}{RGB}{0,100,0}
\definecolor{greeo}{RGB}{91,173,69} %for tikzpictures

\usepackage[backend=biber, style=alphabetic, eprint=true]{biblatex}
\usepackage{hyperref}
\hypersetup{
  colorlinks,
  citecolor=darkblue,
  filecolor=black,
  linkcolor=darkblue,
  urlcolor=darkblue
}
\usepackage{cleveref}

\theoremstyle{definition}
\newtheorem{theorem}{Theorem}[section]

\newtheorem*{theorem*}{Theorem}

\newtheorem{lemma}[theorem]{Lemma}
\newtheorem{proposition}[theorem]{Proposition}
\newtheorem{corollary}[theorem]{Corollary}
\newtheorem{remark}[theorem]{Remark}

\newtheorem*{fact*}{Fact}
\newtheorem{example}[theorem]{Example}
\newtheorem{definition}[theorem]{Definition}

\newtheorem{conjecture}[theorem]{Conjecture}

\newtheorem{question}[theorem]{Question}

\Crefname{openquestion}{Question}{Questions}

\usepackage{tikz}
\usepackage{tikz-3dplot}
\usepackage{tikz-cd}
\usetikzlibrary{tikzmark,calc}

\usepackage{macros}
\begin{document}

\thispagestyle{empty}
\author{Christian Haase}
\address{Christian Haase \\ Freie Universität Berlin}
\email{haase@math.fu-berlin.de}
\author{Kyle Huang}
\address{Kyle Huang \\ BTU Cottbus}
\email{krhuang5@gmail.com}
\title{Smooth $3$-polytopes}

\begin{abstract}
  Smooth lattice polytopes correspond to projective embeddings of
  smooth toric varieties via complete linear series.
  
  For fixed integers $d$ and $n$, there are only finitely many smooth
  lattice $d$-polytopes with $\le n$ lattice points. We describe and
  implement a novel algorithm to classify smooth $3$-polytopes,
  extending previous classifications to all 12,589 smooth
  $3$-polytopes with $\le 50$ lattice points. 

  All generated smooth polytopes satisfy Oda's Conjecture--moreover
  they all have a regular, unimodular triangulation. We also produce
  the smallest smooth polytopes with a negative Ehrhart coefficient,
  motivated by a question by Bruns.

  In terms of general obstructions, we give a new combinatorial proof
  that a smooth $3$-polytope must have triangular or quadrilateral
  faces.
\end{abstract}

\date{\today}

\maketitle

% \tableofcontents

% \newpage

\section{Introdution}
\label{sec:intro}

A \emph{lattice polytope} is the convex hull of finitely many points
in $\mathbb{Z}^d$. A $d$-dimensional lattice polytope $P$ is \emph{smooth} if
each vertex is contained in precisely $d$ edges, and their primitive
directions form a lattice basis of $\Z^d$. Equivalently, $P$ is
smooth if the normal fan of $P$ is a \emph{unimodular fan}, i.e., each
cone in the fan is spanned by a lattice basis.
This combinatorial condition of smoothness arises naturally in
algebraic geometry, as unimodular fans correspond to smooth toric
varieties, and smooth polytopes correspond to ample divisors on such
varieties.

Smooth polytopes are central characters in combinatorial algebraic
geometry. 
While the intersection theory of smooth projective
toric varieties is well-understood \cite{FultonSturmfels}, many basic combinatorial questions concerning smooth
polytopes remain poorly understood.

\subsection{Oda's Conjecture}
Oda's Conjecture is a tantilizing open problem concerning the
relationship between smoothness and another fundamental lattice
polytope property.

\begin{conjecture}[Oda's Conjecture]
    Let $P$ be a smooth polytope. Then $P$ has the Integer
    Decomposition Property (IDP).
\end{conjecture}
See Section \ref{background-and-notation} for a definition of the IDP. Nearly 3 decades old now,
Oda's Conjecture was the subject of an Oberwolfach mini-workshop in 2007. Oda's Conjecture is known for smooth, reflexive $d$-polytopes for $d \leq 9$ \cite{piechnik04_smoothreflexive4, HaasePaffenholzPiechnikSantosUnimodularTriangulations14, coreypayne26}. Oda's Conjecture has been shown for smooth combinatorial cubes \cite{Curtis25}, and Curtis-Liu also recently published an elegant proof in dimension $3$ \cite{curtisliu26}, utilizing a key Lemma from an AI-written proof produced by Micha{\l}ek \cite{michalek26}. 

We highlight that even much stronger conjectures, i.e. that smoothness implies having a
regular unimodular triangulation or even a quadratic (flag, regular, and unimodular)
triangulation, remains wide open (see Conjecture 2.9 of \cite{sturmfels96} and Question 5.1 of \cite{cottonwoodproblems05} attributed to Knutson). 

One difficultly in tackling Oda's Conjecture
(Conjecture \ref{Oda Conjecture}) or its stronger forms lies in the lack of examples: previous work
\cite{Haase_2010, lundman12_classificationsmoothconvex} has only
constructed the smooth $3$-polytopes up to $16$ lattice
points, while Bruns utilized a random procedure to generate support polytopes of unimodular fans \cite{bruns13_questcounterexamplestoric}.

\subsection{Smooth Realizability}

% At the Fourth Geometry Symposium 
In 1986 in Siegen \cite{ewald86_unsolvedproblemscombinatorial}, Günter
Ewald posed the following
question: 
\begin{question}[Ewald's Question] \label{q:Ewald}
    Which face lattices of simple polytopes can be realized by smooth
    polytopes?
\end{question}
We define and discuss face lattices in detail in Section \ref{sec:face lattices}. 
While all simple $d$-polytopes with $d+2$ facets have smooth
realizations~\cite{Kleinschmidt87},
$4$-polytopes with $\geq 7$ facets which are dual to cyclic
polytopes do not~\cite{gretenkort90_existencecertainsmooth}.

Delaunay later identified further conditions on subcomplexes of
$3$-dimensional smooth polytopes~\cite{delaunay05_hyperbolicitytoricreal}. Concretely, the result shows
that any smooth $3$-polytope contains a $2$-face with $\leq 4$
vertices. We provide a new combinatorial proof of this fact in Section \ref{sec:no-dodecahedron}.

\subsection{Results}
\label{sec:results}
We implemented our algorithm in \texttt{C++}, utilizing the \verb|polymake|
system for post-processing of outputted smooth polytopes. The source
code, as well as the outputted smooth $3$-polytopes, can be found at
the GitHub repository
\href{https://github.com/krhuang/SmoothGeneration}{SmoothGeneration},
as well as the Zenodo database at
\cite{zenododatabasesmooth3polytopes}.

\begin{theorem}
  There exist (up to unimodular equivalence) 12589 smooth
  $3$-polytopes with $\leq 50$ lattice points. They all have a regular
  unimodular triangulation--in particular, they satisfy Oda's
  Conjecture.
  61, 227, 607, 564, 321,
  221, 55, 13, and 1 of them have 1, 2, ..., 9 interior lattice
  points, respectively.
\end{theorem}

Their distribution according to \#lattice points is
recorded in Table~\ref{tab:numberLatticePoints} below.
\begin{table}[htb]
  \centering
\begin{tabular}{c|c|@{\ }|c|c}
 \#lattice points & \#polytopes & \#lattice points & \#polytopes\\
 4 & 1 & 28 & 154 \\  
 5 & 0 & 29 & 103 \\
 6 & 1 & 30 & 186 \\
 7 & 1 & 31 & 140 \\
 8 & 3 & 32 & 247 \\
 9 & 4 & 33 & 180 \\
 10 & 6 & 34 & 292 \\
 11 & 5 & 35 & 227\\
 12 & 12 & 36 & 353\\
 13 & 10 & 37 & 256 \\
 14 & 17 & 38 & 411 \\
 15 & 14 & 39 & 335 \\
 16 & 29 & 40 & 541 \\
 17 & 21 & 41 & 431 \\
 18 & 39 & 42 & 651\\
 19 & 30 & 43 & 556\\
 20 & 54 & 44 & 817\\
 21 & 42 & 45 & 652 \\
 22 & 63 & 46 & 903\\
 23 & 56 & 47 & 772\\
 24 & 94 & 48 & 1188\\
 25 & 75 & 49 & 978 \\
 26 & 113 & 50 & 1435\\
 27 & 91 
\end{tabular}
\bigskip

  \caption{Distribution according to \#lattice points of smooth
  $3$-polytopes.}
  \label{tab:numberLatticePoints}
\end{table}
Their distribution according to \#vertices is recorded in
Table~\ref{tab:numberVertices} below.
\begin{table}[htb]
  \centering

\begin{tabular}{c|c}
\# vertices & \# smooth polytopes\\
4 & 4\\
6 & 3108\\
8 & 2514\\
10 & 1471\\
12 & 2788\\
14 & 1527\\
16 & 983\\
18 & 150\\
20 & 37\\
22 & 5\\
24 & 2
\end{tabular}
\bigskip

  \caption{Distribution according to \#vertices of smooth
  $3$-polytopes with $\le 50$ lattice points.}
  \label{tab:numberVertices}
\end{table}

Particularly interesting smooth polytopes are those with a negative Ehrhart coefficient, related to a question by Bruns \cite[Question 7.1]{bruns13_questcounterexamplestoric}--see the discussion in Section \ref{sec:ehrhart-negativity}. 

\begin{theorem} \label{thm:negative-ehrhart}
    There are two $3$-dimensional smooth $3$-polytope with negative Ehrhart coefficients with 42 lattice points. They are the smallest such smooth polytope (by dimension and lattice point count). One such polytope's vertices are given by the columns of the matrix: 
    $$P = \conv \begin{pmatrix}
        0 & 0 & 0 & 0 & 1 & 1 & 9 & 9 \\
        0 & 0 & 1 & 1 & 0 & 0 & 1 & 1 \\
        0 & 10 & 0 & 1 & 0 & 10 & 0 & 1
    \end{pmatrix}$$
    and its Ehrhart polynomial is 
    $$ehr_P(t) = 1 - \frac{t}{2} + 20t^2 + \frac{127}{6} t^3.$$
\end{theorem}

As our algorithm begins with fixing a combinatorial type it also
yields the following smooth realizability result for $3$-dimensional
simple polytopes.
\begin{theorem}
  Let $P$ be a smooth $3$-polytope with $\leq 9$ facets. Then $P$ is
  smoothly realizable. 
\end{theorem}

7 of these smooth realizations were not found on sufficiently-small smooth $3$-polytopes--instead we specialized our algorithm
and relaxed the pruning criteria to allow potentially very large
smooth realizations. Compare with Kleinschmidt's result that any
smooth $d$-polytope with $d+2$ facets is smoothly realizable
\cite{Kleinschmidt87}.

We also prove the following results concerning smooth polytopes. The
first is vital to the functioning of our algorithm, whereas the second
is an interesting observation on interior points of smooth
$3$-polytopes.

\begin{theorem}
  Let $P$ be a $d$-dimensional simple lattice polytope, such that
  every $2$-face is smooth, and $P$ has a smooth vertex. Then $P$ is
  smooth.
\end{theorem}

\begin{theorem}
  Let $P$ be a smooth $3$-polytope with interior lattice
  points which cannot be reached via chiseling the vertex of a smooth polytopes (see Definition
  \ref{def:chiseling}. Let $v_0$ be a vertex, and let $v_1, v_2, v_3$ be the first lattice point on each edge incident to $v_0$. Then $v_1 + v_2 + v_3 - 2v_0 \in \text{int}(P)$. 
\end{theorem}

Our investigations into combinatorial types of smooth polytopes further resulted in a purely combinatorial proof of Delaunay's criterion \cite{delaunay05_hyperbolicitytoricreal}.

\begin{theorem}
    Every smooth $3$-polytope has a triangle or quadrilateral as a face.
\end{theorem}

\subsection{Outline}

We summarize our main results in Section~\ref{sec:results}. In
Section~\ref{background-and-notation} we give the necessary background
and notation, focusing on the polyhedral side of the toric geometry
picture. In Section~\ref{sec:structure} we prove various structural
results on smooth polytopes, which provide critical background for our
algorithm. In Section~\ref{sec:no-dodecahedron}, we provide a purely
combinatorial proof of Delaunay's criterion on smooth
polytopes. Finally, in Section~\ref{sec:algorithm}, we detail our
novel algorithm for classifying smooth $3$-polytopes, using
triangulations of the $2$-sphere. 

\subsection*{Acknowledgements}
We thank Gabriele Balletti, Leonid Monin, Kris Shaw, Justus Springer,
Bernd Sturmfels, and Charles Zhang for their insights and
assistance. During the duration of this project, the second author was
variously supported by the BMS Phase I Stipendium and by the SPP 2458
``Combinatorial Syenrgies'', funded by the Deutsche
Forschungsgemeinschaft (DFG, German Research Foundation)--project
number 539867386.

\section{Background and Notation}
\label{background-and-notation}
We give an overview of the theory of smooth polytopes with a focus on
the combinatorial, polytopal side of the Toric Geometry dictionary,
with brief exposition of the algebra-geometric side. Our goal is for a
reader to come away with the important definitions and an
understanding of the relevant lattice polytopal constructions needed
to study smooth polytopes. Good references for polyhedral theory and
toric geometry are \cite{Ziegler95LecturesonPolytopes} and
\cite{CoxLittleSchenckS11}, respectively.
\subsection{Lattice Polytopes}  
A \textit{lattice polytope} is the convex hull of finitely many points in $\Z^d$. We consider lattice polytopes up to \textit{unimodular equivalence}, i.e. up to affine linear transformations mapping $\Z^d$ isomorphically to $\Z^d$. The lattice points of $P$ are the set $P \cap \Z^d$. 

\begin{definition} \label{def:smooth}
  Let $P$ be a lattice polytope. $P$ is \textit{smooth} if it is
  simple and, at every vertex, the primitive edge-directions form a
  basis for the lattice. Written as a determinant condition, we
  require that
  
  $$\text{det} \left( \left[ \frac{w-v}{gcd(w, v)} \ \middle| \ w \in
      V(P) \text{ and a neighbor of } v \right] \right) = \pm 1, \ 
  \forall \text{vertices } v $$

\end{definition}
  
Equivalently, $P$ is smooth if the normal fan of $P$ is a
\emph{unimodular fan}, i.e., each full-dimensional cone in the fan is
spanned by a lattice basis. Smooth polytopes are also precisely those
lattice polytopes whose associated toric variety $X_P$ is smooth; see
\cite[Theorem 2.4.3]{CoxLittleSchenckS11}.

Collaboration emerging from the AIM workshop ``Combinatorial
challenges in toric varieties'' yielded the following finiteness
result, a starting point for computational investigations of smooth
polytopes.

\begin{theorem}[\cite{bogart15_finitelymanysmooth}] \label{thm:finitely-many}
  Let $n, d \in \mathbb{Z}_{\geq 0}$. There exist finitely many smooth
  $d$-polytope with $\leq n$ lattice points.
\end{theorem}

We say that $P$ has the \textit{IDP} \label{def:IDP} when every
lattice point in its dilate $kP$ can be written as a sum of $k$
lattice points of $P$, for all $k \in \mathbb{Z}_{\geq 2}$. Moreover,
$P$ has the stronger property of having a \textit{unimodular
  triangulation} when there exists a triangulation of $P$ such that
every vertex is a lattice point, and every $d$-simplex is unimodularly
equivalent to $\conv (\{0\} \cup \{ e_i \mid 1 \leq i \leq d \})$, the
\textit{unimodular simplex}.

We are now equipped to state Oda's conjecture, a nearly
three-decades-old conjecture and the most infamous problem concerning
smooth polytopes.  It was the central subject of workshops at the
Mathematisches Institut Oberwolfach (2007) and American Institute of
Mathematics (2009) and is known for $3$-dimensional smooth polytopes
\cite{curtisliu26}, as well as smooth, reflexive $d$-polytopes for $d
\leq 9$ \cite{piechnik04_smoothreflexive4,
  HaasePaffenholzPiechnikSantosUnimodularTriangulations14}. Recent
progress has shown that Oda's Conjecture holds for all combinatorial
cubes \cite{Curtis25}.

\begin{conjecture}[Oda's Conjecture \cite{mfo97_9744, oda2008problems}]
 \label{Oda Conjecture}
    Let $P$ be a lattice polytope. If $P$ is smooth then $P$ has the IDP.
\end{conjecture}

\begin{definition}
  The \emph{cone over} $P \subset \mathbb{R}^d$ is the polyhedral
  cone $C(P) = \{\lambda (x,1) \mid x \in P, \lambda \geq 0\}$ in
  $\R^d \times \R$.
\end{definition}

% The Hilbert basis $\mathcal{H}$ is the minimal generating set of $C(P) \cap \Z^d$. 

\begin{figure}[h]
    \centering
    \includegraphics[scale = .3]{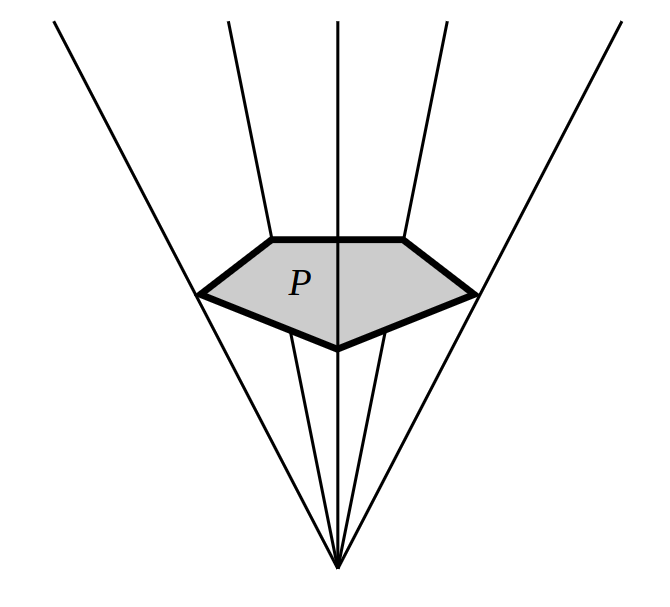}
    \cprotect\caption{The cone over $P$. The Integer Decomposition Property (see page~\pageref{def:IDP}) concerns representing lattice points of $C(P)$ as summations of lattice points of $P \times \{1\}$. Figure from \cite{CoxLittleSchenckS11}.}
    \label{fig:cone over P}
\end{figure}

There is a rich interplay between discrete geometry and commutative algebra, arising from studying the semigroup algebra $R_P = \mathbb{k}[C(P) \cap \Z^{d+1}]$. For instance, $P$ has the IDP if and only if $R_P$ is generated in degree $1$. 

We can record semigroup relations in $C(P) \cap \Z^d$ via commutative algebra.

\begin{definition} \label{def:toric-ideal}
Let $P$ be a lattice polytope, and let $\mathcal{A} = (P \times \{1\}) \cap \Z^{d+1}$. Then $\N \mathcal{A} \subseteq C(P) \cap \mathbb{Z}^{d+1}$ is an affine semigroup. Its associated semigroup algebra hence has generators $x_a$ for every lattice point $a \in P \cap \mathbb{Z}^d$. This yields a map 
    \begin{align*}
        \Phi_P : \mathbb{C} [\N \mathcal{A}] & \to \mathbb{C} [t_1^{\pm 1}, ..., t_d^{\pm 1}, t_{d+1}] \\
        x_a & \mapsto t^a = t_1^{a_1} \cdot ... \cdot t_d ^{a_d} \cdot t_{d+1}.
    \end{align*}
    The kernel of $\phi_P$ is the \textit{toric ideal} of $P$, and is $\C$-spanned by binomials encoding affine dependencies between the lattice points of $P$.
\end{definition}
\begin{remark}
    The affine semigroup $\N\mathcal{A}$ coincides with the affine semigroup $C(P) \cap \Z^{d+1}$ precisely when $P$ has the IDP.
\end{remark}

We state Bøgvad's conjecture, which can be connected combinatorially to quadratic triangulations \cite{haase09_quadraticgroebnerbases}. Bøgvad's conjecture has been proven for surfaces \cite{bruns97_normalpolytopestriangulations}, smooth reflexive $d$-polytopes for $d \leq 7$ \cite{piechnik04_smoothreflexive4, HaasePaffenholzPiechnikSantosUnimodularTriangulations14}, and polytopes with Picard number $2$ \cite{ewald93_representationhirzebruchkleinschmidt}.

\begin{conjecture}[Bøgvad's Conjecture, 1994] 
    The toric ideal (see Definition \ref{def:toric-ideal}) of a smooth polytope can always be generated in degree two.
\end{conjecture}

Oda's Conjecture and Bøgvad's Conjecture would both simultaneously follow from the stronger statement that every smooth polytope has a quadratic triangulation, as discussed by Sturmfels \cite[Conjecture 2.9]{sturmfels95}; see also Question 5.1 of \cite{cottonwoodproblems05}. These conjectures have been the seeds for fruitful lines of research, resulting in a hierarchy of properties. We omit definitions of several of the following properties, for which we refer the reader to \cite{HaaseHibiMaclagan07}. 

%It is clear that (RUT) $\rightarrow$ (UT) $\rightarrow$ (IDP). Moreover these properties live within a broader hierarchy of properties of lattice polytopes.
\begin{proposition}[Hierarchy of Properties {\cite{HaaseHibiMaclagan07}}] \label{prop:hierarchy}
    Let $P$ be a lattice polytope in $\R^d$ and $C = C(P) \subset \R^{d+1}$ be the cone over $P$. Then each property in the list implies any of the later ones.

        \begin{enumerate}
        \item $P \cap \Z ^d$ is totally unimodular
        \item Any pulling triangulation of $P$ is unimodular
        \item $P$ has a regular unimodular triangulation
        \item $P$ has a unimodular triangulation
        \item $P$ has a unimodular binary cover
        \item $P$ has a unimodular cover
        \item $C$ has a Hilbert cover
        \item $C$ has the integer Carath\'eodory Property
        \item $P$ has the IDP
    \end{enumerate}
\end{proposition}

A substantially larger diagram of lattice polytope properties is illustrated as Figure 1 of the survey by Ferroni and Higashitani \cite{ferronihigashitani24}, see also the introduction of \cite{morales26}. There exist examples showing that each implication is strict, i.e., an example with property (i) but not (i+1); see \cite{HaaseHibiMaclagan07}. Notably, none of these examples are smooth. 

Two observations guide folkloric intuition that a counterexample to Oda's or Bøgvad's Conjecture, if it exists, ought to be ``small''. Firstly, Haase and Hoffman observed that a lattice $d$-polytope with all edges having lattice length $\geq 2d(d+1)$ has the IDP \cite{haase17_convexnormalpairs}, extending prior work by Gubeladze \cite{gubeladze12_convexnormalityrational}. 

We also have Bruns' concept of a \textit{robust} smooth polytope--a smooth polytope $P$ such that for every proper face $F$ of $P$ there emanates an edge of lattice length $1$  \cite[Corollary 6.3]{bruns13_questcounterexamplestoric}--in other words it cannot be \textit{chiseled} (see Definition \ref{def:chiseling}) on any proper face. Bruns observed that such robust polytopes are the minimal possible counterexamples to either Oda's or B\o gvad's conjectures--if a counterexample exists, a smaller, robust counterexample must also exist.

\begin{figure}[h]
    \centering
        \begin{tikzpicture}[scale=1]
        \coordinate (Origin)   at (0,0);
        \coordinate (XAxisMin) at (-.5,0);
        \coordinate (XAxisMax) at (4,0);
        \coordinate (YAxisMin) at (0,-.5);
        \coordinate (YAxisMax) at (0,3.2);
        \draw [thin, gray,-latex] (XAxisMin) -- (XAxisMax);% Draw x axis
        \draw [thin, gray,-latex] (YAxisMin) -- (YAxisMax);% Draw y axis

        \foreach \x in {0,1,2, 3}{% Two indices running over each
            \foreach \y in {0,1,2, 3}{% node on the grid we have drawn 
                \node[draw,circle,inner sep=1pt,fill] at (\x,\y) {};
            }
        }

        \coordinate (B) at (0, 2);
        \coordinate (C) at (2, 2);
        \coordinate (D) at (2, 0);

        \draw (Origin) to (B);
        \draw (B) to (C);
        \draw (C) to (D);
        \draw (D) to (Origin);
        \draw [fill opacity = .5, fill = gray] (Origin) -- (B) -- (1, 2) -- (2, 1) -- (D) -- cycle;

        \draw [dashed] (3.2, -.2) to (-.3, 3.3);

        \coordinate (X2AxisMin) at (6,1.5);
        \coordinate (X2AxisMax) at (10,1.5);
        \coordinate (Y2AxisMin) at (8,-.5);
        \coordinate (Y2AxisMax) at (8,3.5);

        \draw [thin, gray,  fill = gray, fill opacity = .5, opacity = .5] (6.2, -.3) -- (6.2, 3.3) -- (9.8, 3.3) -- (9.8, -.3) -- cycle;
        
        \draw [thin, gray,-latex] (X2AxisMin) -- (X2AxisMax);% Draw x axis
        \draw [thin, gray,-latex] (Y2AxisMin) -- (Y2AxisMax);% Draw y axis
        
        \draw [black,-latex] (X2AxisMax) -- (X2AxisMin);% Draw x axis
        \draw [black,-latex] (Y2AxisMax) -- (Y2AxisMin);% Draw y axis

        \draw [black, dashed, -latex] (8, 1.5) to (10, 3.5);
    \end{tikzpicture}
    \includegraphics[scale = .40]{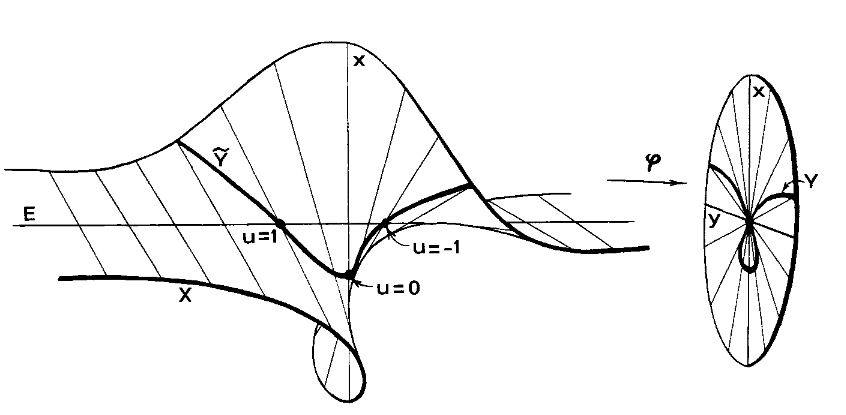}
    \caption{Chiseling a polytope corresponds to stellar subdivision of its normal fan, which corresponds to equivariant blowups of its toric variety. These three perspectives are visualized above. Blowup figure from \cite{hartshorne77}.} 
    \label{fig:chiseling and equivariant blowups}
\end{figure}
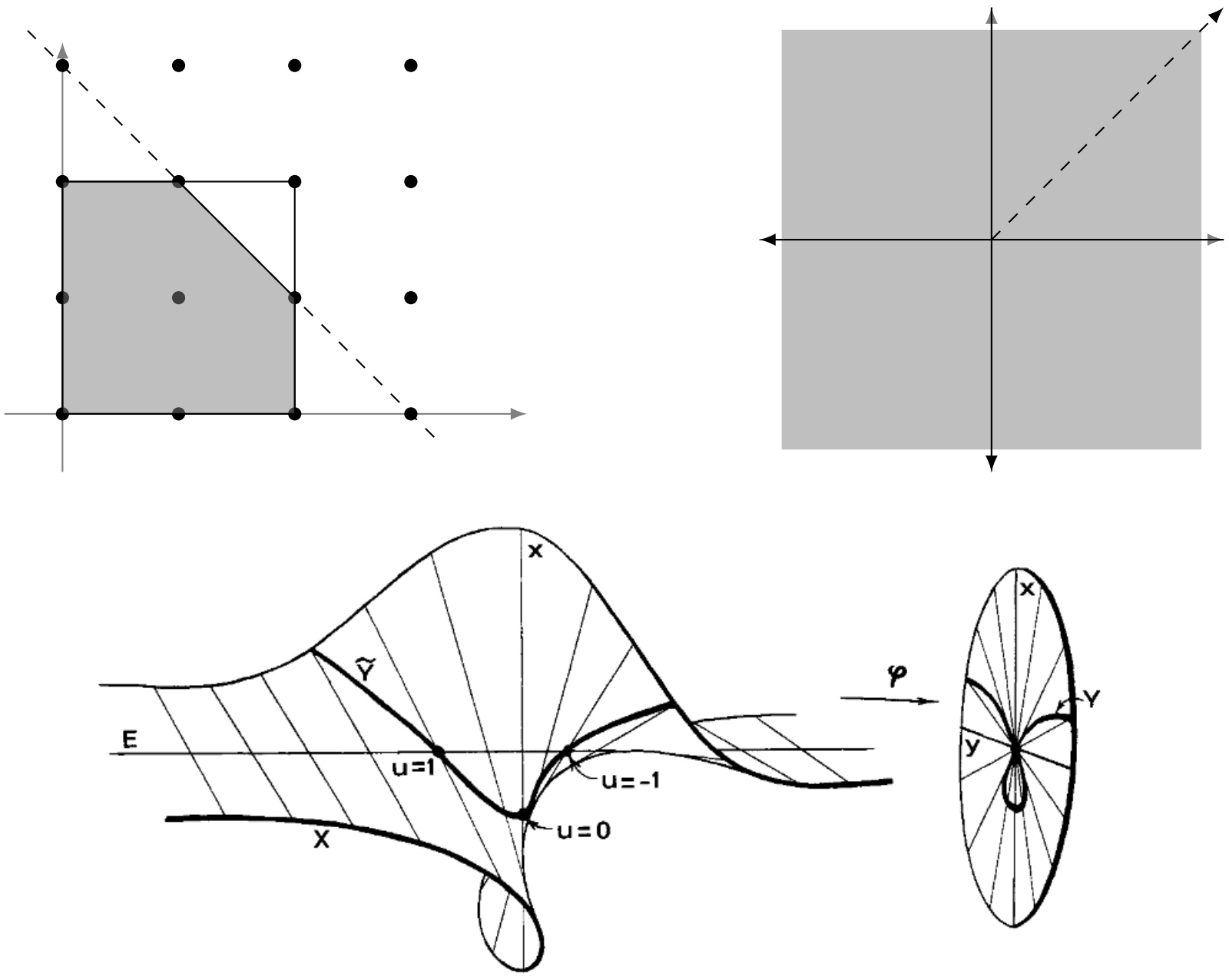

%To preempt our discussion of hollow $3$-polytopes in Section \ref{sec:interior-points}, we define an important construction known as \textit{chiseling} critical to Bruns' investigation of Oda and Bøgvad's conjectures. 
Given a smooth polytope $P$, chiseling $P$ along a face $F$ yields a new smooth polytope corresponding to the equivariant blowup of the toric variety $X_P$ at the orbit corresponding to $F$; see Figure \ref{fig:chiseling and equivariant blowups}.

\begin{definition} \label{def:chiseling}
    Let $P$ be a smooth polytope with proper face $F$. Let $H$ denote the hyperplane passing through all lattice points at distance one along edges emanating from $F$. The cut of $P$ by $H$ is the \textit{chiseling} of $P$ along $F$. 
\end{definition}

\subsection{Face Lattices} \label{sec:face lattices} Many questions surrounding smooth polytopes concern the combinatorial conditions imposed by smoothness. We first give the important definitions and basic background.

\begin{definition}\label{def:polytopal-complex}
    A \textit{polytopal complex} $\mathcal{C}$ is a finite collection of polytopes in $\R^d$ such that 
    \begin{enumerate}
        \item the empty polytope is in $\mathcal{C}$,
        \item if $P \in \mathcal{C}$ then all the faces of $P$ are also in $\mathcal{C}$,
        \item the intersection $P \cap Q$ of two polytopes $P, Q \in \mathcal{C}$ is a face of both $P$ and $Q$.
    \end{enumerate}
\end{definition}

\begin{definition}
    The \emph{face lattice} of a polytope $P$ is the partially ordered set (poset) $L(P)$ consisting of all faces of $P$ ordered by inclusion. This poset is graded by the dimension of the respective face. 
    %The number $f_k$ of $k$-dimensional faces of $P$ forms the \emph{f-vector} $f=(f_0,\dots,f_{\dim(P)-1})$. 
\end{definition}

We are mostly concerned with polytopal complexes coming from polytopes.

\begin{definition}
    Let $P$ be a polytope. The \textit{boundary complex} is the complex of all proper faces of $P$. Its \textit{face poset} is the face lattice of $P$ without $P$, i.e., $L(P) \setminus \{P\}$. 
\end{definition}

In 1986 in Siegen \cite{ewald86_unsolvedproblemscombinatorial}, Günter Ewald posed the following question: 
% \emph{Let $\Delta$ be a simplicial $( d - 1)$-dimensional spherical complex. Then, does
% there exist a spherical complex $\Delta'$ combinatorially equivalent to $\Delta$ such that $\Delta'$
% determines a complete unimodular fan ?}
\begin{question}[Ewald's Question] \label{q:Ewald}
    Which face lattices of simple polytopes can be realized by smooth polytopes? 
\end{question}

Kleinschmidt showed that every simple $d$-dimensional polytope with up
to $d+2$ facets has a smooth realization
\cite{Kleinschmidt87}.
On the other hand, Gretenkort, Kleinschmidt and Sturmfels showed that
the dual to the $4$-dimensional cyclic polytope on at least $7$
vertices does not have a smooth realization, by identifying forbidden
subcomplexes in the boundary complex of the polytope
~\cite{gretenkort90_existencecertainsmooth}, thus giving an example of
a simple polytope with $d+3$ facets in dimension $4$ without a smooth realization. Delaunay later
identified further conditions on subcomplexes of $3$-dimensional
smooth polytopes \cite{delaunay05_hyperbolicitytoricreal}. Concretely,
the result shows that any smooth $3$-polytope contains a $2$-face with
$\leq 4$ vertices. This was reproven by Ayzenberg
\cite{ayzenberg16_toricmanifoldsover}, using a unimodular
Gau\ss-Bonnet theorem. We provide a purely combinatorial proof in Section \ref{sec:no-dodecahedron}. 

%\marginar{rephrase this?}
%Such face lattices can also be regarded as a spherical simplicial complex, also referred to as the boundary complex. 
In dimension $3$ boundary complexes and face lattices of convex
polytopes are well-understood. A lengthier discussion can be found in
\cite[Section 4.1]{Ziegler95LecturesonPolytopes}. We begin with an
observation due to Steinitz's theorem \cite{Steinitz22}.

\begin{proposition}
    Let $P$ be a simple $3$-polytope. Then its boundary complex yields (via its $1$-skeleton) a planar graph with every vertex having degree $3$. The planar dual to this graph is a planar triangulation.

    Moreover, a planar graph is the graph of a simple $3$-polytope if and only if every vertex has degree $3$, and it is $3$-connected.
\end{proposition}
\begin{proof}
    Note that the boundary of a $3$-polytope is homeomorphic to the sphere $S^2$. Thus the observations on the boundary complex follow easily from considering that the $2$-sphere $S^2$ without a point is homeomorphic to the plane $\R^2$. 

    The second observation is directly from Steinitz's theorem \cite{Steinitz22}. 
\end{proof}
We also observe that the $f$-vectors of simple $3$-polytopes are fully determined by the number of facets, due to the Euler characteristic (compare with the first three columns of Table~\ref{fig:plantri computation table}). 
\begin{proposition} \label{prop:vertex edge facet counts}
    Let $P$ be a simple $3$-polytope with $f$ facets. Then it has $2f-4$ vertices and $3f-6$ edges. Dually, a planar triangulation with $n$ vertices has $2n-4$ triangles and $3n-6$ edges.
\end{proposition}
\begin{comment}
\kyle{this doesn't need a proof}
\begin{proof}
    This statement is an easy consequence of Euler characteristic and being simple. If we let $V, E, F$ denote the number of vertices, edges, and facets of $P$ then we have
    \begin{align*}
        V - E + F & = 2 \\
        E & = \frac{3V}{2} \\
    \end{align*}
    as every vertex is incident to three edges, and every edge is incident to two vertices. Solving this system yields the above numbers. 
\end{proof}
\end{comment}

    Such $3$-connected planar triangulations can be generated almost as quickly as they can be read by \verb|plantri|, as detailed in Section \ref{sec:packages}. This is the starting point for our algorithm which builds smooth polytopes of a particular combinatorial type.

\section{Structure of smooth polytopes}
\label{sec:structure}
Here we prove results relating to the structure of smooth polytopes. Theorem~\ref{thm:one vertex smooth} is critical to our classification algorithm, while our observations on interior lattice points yield Theorem~\ref{thm:interior point is 111}. Finally, we discuss lattice point bounds which reduce the search space, assisting the practical runtime of the classification. 

\subsection{A Sufficient Condition for Smoothness}
One persistently useful tool is positioning smooth lattice polytopes with a vertex at the origin and its incident edges on the axes.
\begin{definition} \label{def:standard-position}
  Let $v$ be a smooth vertex of a lattice polytope $P$. We say that $P$ is in \textit{standard position with respect to} $v$ if $v$ lies at the origin and its neighboring vertices $\{v_i\}$ lie at $a_i e_i$ for positive integers $a_i$. 
\end{definition}

We have the following Proposition.
\begin{proposition} \label{prop: standard position}
    Let $P$ be a $d$-polytope with a smooth vertex $v$. Then there exists a affine unimodular transformation $A$ such that $A(P)$ is in \textit{standard position with respect to} $A(v)$. 
\end{proposition}

We use the notion of standard position to present the theorem at the core of our algorithm, enabling us to build smooth $3$-polytopes by gluing together smooth polygons. 

\begin{theorem} \label{thm:one vertex smooth}
    Let $P$ be a $d$-dimensional simple lattice polytope, such that every $2$-face is smooth, and $P$ has a smooth vertex. Then $P$ is smooth. 
\end{theorem}

\begin{proof}
    Let $P$ be in standard position with respect to its smooth vertex, call it $v$. Consider a neighboring vertex $(a, 0, ..., 0)$, call it $w$. We wish to show that $w$ is smooth.
    
    Consider the primitive edge directions emanating from $w$. First, note that the edge $v_1 - w$ contributes a primitive edge direction $(-1, 0, ..., 0)$. The tangent cone of $v$ is spanned by the standard basis vectors, so the $2$-dimensional faces containing the edge $\{v, w\}$ lie on each of the $x_1 x_i$-planes for $i \ne 1$.     As the $2$-faces of $P$ are smooth, the other primitive edge directions emanating from $w$ take the form $(b_i, 0, ..., 0, 1, 0, ..., 0)$, with the $1$ in index $i$. Together, these primitive edge directions form the columns of the following upper triangular matrix:

    \[
    \begin{bmatrix} 
    -1 & b_2 & b_3 & \dots  & b_d\\
    0 & 1 & 0 & \dots & 0\\
    0 & 0 & 1 & \dots & 0 \\
    \vdots & \vdots & \vdots & \ddots  & \vdots \\
    0 & 0 & 0 & \dots & 1
    \end{bmatrix}
    \]

    Hence they form a lattice basis of $\mathbb{Z}^d$. 

    Having seen that $w$ is smooth, we can apply this argument repeatedly, traveling through a spanning tree of the vertices of $P$, to see that all its vertices are smooth. 
\end{proof}
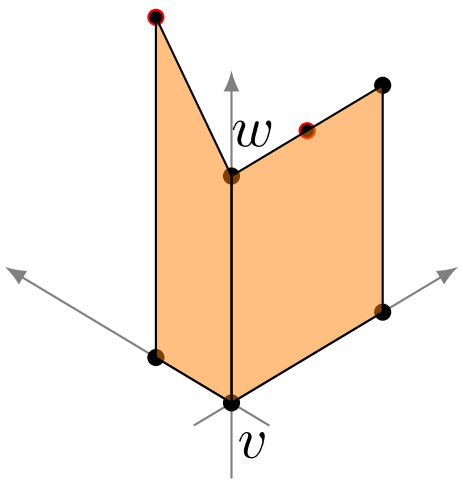
\begin{figure}[h]
    \centering
    \begin{tikzpicture}
            \coordinate (Origin)   at (0,0);
            \coordinate (XAxisMin) at (-.25,-.15);
            \coordinate (XAxisMax) at (1.5,.9);
            \coordinate (YAxisMin) at (0,-.5);
            \coordinate (YAxisMax) at (0,2.2);
            \coordinate (ZAxisMin) at (.25, -.15);
            \coordinate (ZAxisMax) at (-1.5, .9);
            
        \draw [thin, gray,-latex] (XAxisMin) -- (XAxisMax);% Draw x axis
        \draw [thin, gray,-latex] (YAxisMin) -- (YAxisMax);% Draw y axis
        \draw [thin, gray,-latex] (ZAxisMin) -- (ZAxisMax);% Draw z axis

        %vertices of the figure
        \node[shape = circle, draw = black, fill, inner sep = 1pt] (A) at (0, 0) {};
        \node[shape = circle, draw = black, fill, inner sep = 1 pt] (B) at (1, .6) {};
        \node[shape = circle, draw = black, fill, inner sep = 1 pt] (C) at (1, 2.1) {};
        \node[shape = circle, draw = black, fill, inner sep = 1 pt] (D) at (0, 1.5) {};
        
        \node[shape = circle, draw = black, fill, inner sep = 1 pt] (E) at (-.5, .3) {};
        
        \node[shape = circle, draw = red, fill, inner sep = 1 pt] (E) at (.5, 1.8) {};
        \node[shape = circle, draw = red, fill, inner sep = 1 pt] (F) at (-.5, 2.55) {};

        \coordinate (Bpt) at (1, .6);
        
        \coordinate (Cpt) at (1, 2.1);
        \coordinate (Dpt) at (0, 1.5);
        \coordinate (Ept) at (-.5, .3);
        \coordinate (Fpt) at (-.5, 2.55);

        \draw[fill opacity = .5, fill = orange] (Origin) -- (Bpt) -- (Cpt) -- (Dpt) -- cycle;
        \draw[fill opacity = .5, fill = orange] (Origin) -- (Ept) -- (Fpt) -- (Dpt) -- cycle;
        \node at (.14, -.28) {$v$};
        \node at (.14, 1.78) {$w$};
    \end{tikzpicture}
    \cprotect\caption{An illustration of the the proof of Theorem 3.3, for $d=3$. By smoothness, the primitive edge-directions of $w$ (indicated by red points) have $y$ and $z$ coordinate at most $1$, respectively.}
    \label{fig:one vertex smooth}
\end{figure}

The next Example is a counterexample to Theorem \ref{thm:one vertex smooth} without the assumption that one vertex is smooth. We remark that it is unimodularly equivalent to the better-known Reeve's simplex with height $2$. 

\begin{example} \label{ex:one vertex smooth}
    Consider the $3$-dimensional polytope 
    $$P = \text{conv}((1, 0, 0), (0, 0, 1), (0, 1, 0), (1, 1, 1))$$  
    formed by the convex hull of 4 vertices of the $0$-$1$ cube. Each of its facets is smooth, but $P$ is not smooth and moreover does not have the IDP. 
    \begin{figure}[h] \label{fig: non-smooth Cayley sum}
        \centering
        \tdplotsetmaincoords{33}{0}
        \begin{tikzpicture}[tdplot_main_coords, line join=bevel,z=7, scale = 1.5]
            \coordinate (Origin)   at (0,0, 0);
            \coordinate (XAxisMin) at (-.5,0, 0);
            \coordinate (XAxisMax) at (1.7,0, 0);
            \coordinate (YAxisMin) at (0,-.5, 0);
            \coordinate (YAxisMax) at (0,1.7, 0);
            \coordinate (ZAxisMin) at (0, 0, -.5);
            \coordinate (ZAxisMax) at (0, 0, 2.7);
            
        \draw [thin, gray,-latex] (XAxisMin) -- (XAxisMax);% Draw x axis
        \draw [thin, gray,-latex] (YAxisMin) -- (YAxisMax);% Draw y axis
        \draw [thin, gray,-latex] (ZAxisMin) -- (ZAxisMax);% Draw z axis

        \foreach \x in {0,1,}{% Two indices running over each
            \foreach \y in {0,1}{% node on the grid we have drawn 
                \foreach \z in {0,1}{
                    \node[draw,circle,inner sep=.5pt,fill] at (\x,\y, \z) {};
                }
            }
        }

        \coordinate (A) at (0, 0, 1);
        \coordinate (B) at (1, 0, 0);
        \coordinate (C) at (0, 1, 0);
        \coordinate (D) at (1, 1, 1);
    
        \draw (A) to (B);
        \draw (A) to (C);
        \draw[dashed] (A) to (D);
        \draw (B) to (C);
        \draw (B) to (D);
        \draw (C) to (D);
        %drawing the faces
        \draw[opacity = .5, fill=greeo] (A) -- (B) -- (C) -- cycle;
        \draw[opacity = .5, fill=greeo] (C) -- (D) -- (B) -- cycle;        
        \end{tikzpicture}
        \cprotect\caption{A counterexample to Theorem \ref{thm:one vertex smooth} without the assumption that one vertex is smooth. The second dilation contains the lattice point $(1, 1, 1)$ which is not a sum of two lattice points of $P$.}
        \label{fig:one vertex smooth example}
    \end{figure}
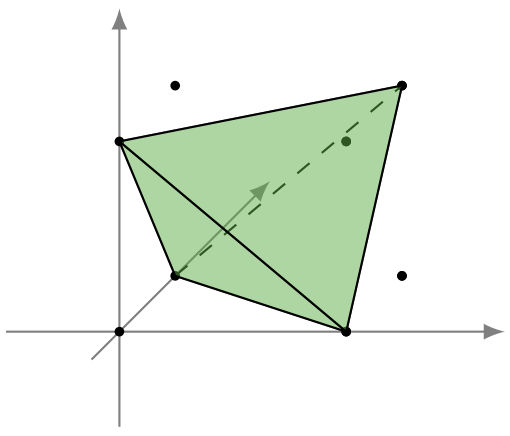
\end{example}

\subsection{Interior lattice points}
\label{sec:interior-points}
We discuss constraints on the interior lattice points of smooth polytopes.

\begin{theorem} \label{thm:interior point is 111}
    Let $P$ be a smooth $3$-polytope with interior lattice points. Suppose further that $P$ cannot be reached via chiseling the vertex of a smooth polytope (see Definition \ref{def:chiseling}). Then, if $P$ is in standard position, $(1, 1, 1)$ is an interior point of $P$. 
\end{theorem}
    Consider the following example showing that Theorem \ref{thm:interior point is 111} fails without the requirement that $P$ is not a chiseling; see also Figure \ref{fig:interior point is 111 counterexample}. 
\begin{example}
    Consider the dilation $4 \Delta_3$ of the unimodular $3$-simplex, embedded with vertices $(0, 0, 0), (0, 0, 4), (4, 0, 4), (0, 4, 4)$. Chiseling the origin vertex then yields a smooth $3$-polytope with a vertex at $(0, 0, 1)$. Putting $P$ in standard position with respect to $(0, 0, 1)$ amounts to a translation by $(0, 0, -1)$. We observe that $(1, 1, 2)$ is on the boundary of $P$ and \textit{not} an interior point of $P$. 
    \begin{figure}[h]
        \centering
        \begin{tikzpicture}[line join=bevel,z=7]
            \coordinate (Origin)   at (0,0, 0);
            \coordinate (XAxisMin) at (-.5,0, 0);
            \coordinate (XAxisMax) at (2.2,0, 0);
            \coordinate (YAxisMin) at (0,-.5, 0);
            \coordinate (YAxisMax) at (0,2.2, 0);
            \coordinate (ZAxisMin) at (0, 0, -.5);
            \coordinate (ZAxisMax) at (0, 0, 2.7);
            
        \draw [thin, gray,-latex] (XAxisMin) -- (XAxisMax);% Draw x axis
        \draw [thin, gray,-latex] (YAxisMin) -- (YAxisMax);% Draw y axis
        \draw [thin, gray,-latex] (ZAxisMin) -- (ZAxisMax);% Draw z axis

        \coordinate (A) at (0, 0, 1);
        \coordinate (B) at (1, 0, 1);
        \coordinate (C) at (0, 1, 1);
        \coordinate (D) at (0, 0, 4);
        \coordinate (E) at (4, 0, 4);
        \coordinate (F) at (0, 4, 4);
        \draw[fill] (A) circle[radius = 1 pt];
        \draw[fill] (B) circle[radius = 1 pt];
        \draw[fill] (C) circle[radius = 1 pt];
        \draw[fill] (D) circle[radius = 1 pt];
        \draw[fill] (E) circle[radius = 1 pt];
        \draw[fill] (F) circle[radius = 1 pt];
        \draw[opacity = .5, fill = red] (A) -- (B) -- (C) -- cycle;
        \draw[dashed] (A) to (D);
        \draw (B) to (E);
        \draw (C) to (F);
        \draw[dashed] (D) to (E);
        \draw[dashed] (D) to (F);
        \draw (E) to (F);
        
        \draw[opacity = .5, fill = blue] (B) -- (C) -- (F) -- (E) -- cycle;

        \node[draw,shape = circle, inner sep = .5pt, fill, black] (pt) at (1, 1, 3) {};

        \end{tikzpicture}
        \caption{A counterexample to Theorem \ref{thm:interior point is 111} without the assumption that $P$ cannot be reached via chiseling. The unique interior point has coordinates (1, 1, 3)}
        \label{fig:interior point is 111 counterexample}
    \end{figure}
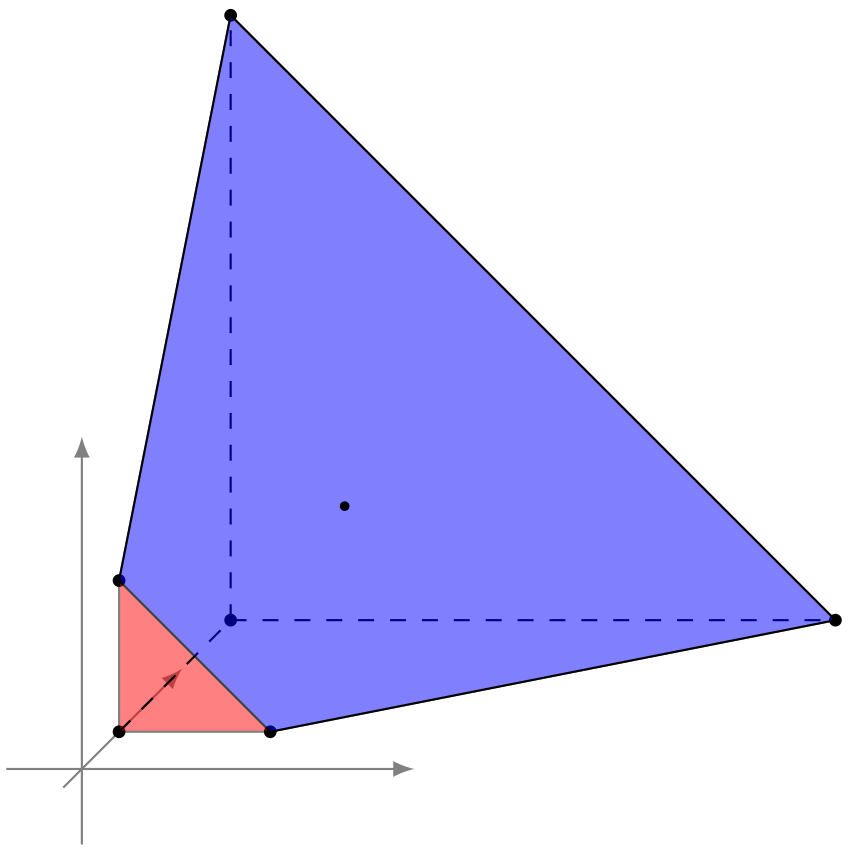
\end{example}

We proceed with the proof of Theorem \ref{thm:interior point is 111}, which follows from some casework. 
\begin{proof}
Consider the three facets $F_1, F_2, F_3$ incident to the origin, lying in the $xy$-, $xz$-, and $yz$-planes respectively. The previous example informed us that one of $F_i$ being $\Delta_2$ should be handled separately. 

First consider if none of $F_i$ are $\Delta_2$. Then each $2$-polytope necessarily contains the point $(1, 1)$--considering the embedding in $\mathbb{R}^3$ we see that $P$ necessarily contains all the vertices of the $[0,1]^3$ cube except for $(1, 1, 1)$. 

Let $p = (x, y, z)$ be an interior point of $P$. Then $P$ contains an $\epsilon$-ball around $(x, y, z)$. As $x, y, z$ are positive integers the convex hull of this ball with the aforementioned points in the $0-1$ cube yields $(1, 1, 1)$ as an interior point: for $x \geq y \geq z \geq 1$, we have the convex combination

$$(1, 1, 1) = \frac{1}{x} (x, y, z) + (1-\frac{y}{x}) (0, 1, 1) + \frac{y-z}{x} (0, 0, 1) + \frac{z-1}{x} (0, 0, 0).$$

Now noting that $P$ contains an $\epsilon$-ball around $(x, y, z)$ and that $\frac{1}{x} > 0$, we see that $(1, 1, 1)$ is necessarily an interior point of $P$. 

It remains to consider the case if one of the $F_i$ is the unimodular triangle $\Delta_2$. Consider the neighboring face $F_1$, which in standard position (with the $x$-axis being the edge neighboring $\Delta_2$) is visualized in the following diagram, with dashed lines representing the possible position of a face of $F_1$\\
\begin{center}
    \begin{tikzpicture}[scale=1]
        \coordinate (Origin)   at (0,0);
        \coordinate (XAxisMin) at (-.5,0);
        \coordinate (XAxisMax) at (4.7,0);
        \coordinate (YAxisMin) at (0,-.5);
        \coordinate (YAxisMax) at (0,2.3);
        \draw [thin, gray,-latex] (XAxisMin) -- (XAxisMax);% Draw x axis
        \draw [thin, gray,-latex] (YAxisMin) -- (YAxisMax);% Draw y axis

        \foreach \x in {0,1, ..., 4}{% Two indices running over each
            \foreach \y in {0,1,2}{% node on the grid we have drawn 
                \node[draw,circle,inner sep=1pt,fill] at (\x,\y) {};
            }
        }

        \node[draw, circle, inner sep = 1pt, fill, red] at (3, 1) {}; 

        \coordinate (B) at (0, 1);
        \coordinate (D) at (1, 0);

        %\draw (Origin) to (B);
        \draw (D) to (Origin);
        \draw [gray, dashed] (D) to (-.5, 1.5);
        \draw [gray, dashed] (D) to (1, 1.5);
        \draw [gray, dashed] (D) to (2.5, 1.5);
        \draw [gray, dashed] (D) to (4, 1.5);
    \end{tikzpicture}
\end{center} 

The red point $(3, 1)$ must be a point of $F_1$ since the three leftmost dashed lines are impossible for $P$. The first forces $P$ to be the unimodular simplex $\Delta_1$, while the second yields $x+y = 2$ as a supporting hyperplane, contradicting that $P$ has an interior point. The third dashed line yields $P$ as a chiseling, also a contradiction to our assumption.

Applying the same argument for $F_2$ yields that $P$ necessarily contains the points 
$$(0, 0, 1), (3, 0, 1), (0, 3, 1),$$
which contain $(1, 1, 1)$ in the interior of its convex hull. Combined with the fact that $P$ has an interior point, and hence some point of the form $(a, b, c)$ for $c > 1$, yields that $(1, 1, 1)$ is an interior point of $P$. 
\end{proof}

\subsection{Lattice point bounds}
We discuss lattice point bounds which assist our algorithm. We first
recall the following Theorem, first conjectured by Coleman in 1978 and
proven by Kołodziejczyk and Olszewska \cite{KOLODZIEJCZYK2007}.

\begin{theorem}[Coleman's Conjecture] \label{thm:Coleman}
    Let $P$ be a lattice polygon with $n$ vertices and $g$ interior
    lattice points. Let $b$ denote the number of lattice points on the
    boundary of $P$. Then

    \begin{equation} \label{eq:Coleman}
        b \leq 2g - n + 10.
    \end{equation}
\end{theorem}

\begin{corollary} \label{cor:Coleman}
  If the lattice polygon $P$ has $n \ge 5$ vertices and $g$ interior
  lattice points, then $2g \ge n-4$.
\end{corollary}

\begin{proof}
  All polygons with $g=0$ have $n \le 4$. Hence, $g \ge 1$ for $n =
  5$.
  For $n \ge 6$, the inequality follows by plugging $b \ge 6$
  into~\eqref{eq:Coleman}.
\end{proof}

Now we can prove a useful lattice point bound.

\begin{lemma} \label{lemma:lattice-point-bound}  
  Let $P$ be a simple $3$-polytope with $f$ facets. Then $P$ has at  
  least $3f-10$ lattice points.
\end{lemma}

\begin{proof}
  For a facet $F$ of $P$, we denote $n(F)$ its number of vertices and
  $g(F)$ its number of relative interior lattice points.
  We partition the set of facets $\mathcal F$ into triangles and
  quadrilaterals $\mathcal F_{n \le 4}$ and $n$-gons for $n \ge 5$,
  $\mathcal F_{n \ge 5}$. As every edge is in two facets, we have
  \begin{align*}
    2e & = \sum_{F \in \mathcal F} n(F) \ 
    = \sum_{F \in \mathcal F_{n \le 4}} n(F) 
    + \sum_{F \in \mathcal F_{n \ge 5}} n(F) \\
    & \le \ 4 f + \sum_{F \in \mathcal F_{n \ge 5}}
      (n(F)-4)
    \ \le \ 4 f + \sum_{F \in \mathcal F_{n \ge 5}} 2g(F).
  \end{align*}
  The last inequality is from Corollary \ref{cor:Coleman}. Hence, there are at least \
  $$\sum_{F \in \mathcal F_{n \ge 5}} g(F)
  \ge e-2f = f-6$$
   lattice points in the interiors of facets. Together
  with the $v = 2f-4$ vertices, we must have at least $3f-10$ lattice
  points.
\end{proof}

We have a minor improvement on Lemma $\ref{lemma:lattice-point-bound}$
when $P$ has sufficiently many facets.

\begin{corollary} \label{cor:practical-LP-bound}
    Let $P$ be a smooth $3$-polytope with $f$ facets, for $f \geq
    9$. Then $P$ has at least $3f-9$ lattice points.
\end{corollary}
\begin{proof}
  Via the proof of the previous Lemma we already see that $P$ has at
  least $3f-10$ lattice points on its boundary. We analyze the
  equality case of Lemma~\ref{lemma:lattice-point-bound}. Note that,
  via the inequalities, we see that $P$ has no triangle
  faces. Moreover, for the last equality to hold, its
  non-quadrilateral faces must be hexagons, in order to satisfy $2g =
  n-4$.

  The classification of hollow smooth 3-polytopes in \cite[Appendix
  A]{rocco13_polyhedraladjunctiontheory} yields that such a $P$ cannot
  be hollow, for $f \geq 9$.
\end{proof}

% \newpage
\section{No smooth dodecahedron}
\label{sec:no-dodecahedron}

Already in dimension $3$, not every simple polytope can be realized
smoothly.
\begin{theorem}
  \label{thm:no-smooth-dodecahedron}
  Every smooth $3$-polytope has a triangle or quadrilateral as a
  face.
\end{theorem}
This rules out, in particular, the dodecahedron and other fullerenes.
% giving a negative answer to the first of our Teaser Questions.
The above theorem was first observed by
Delaunay~\cite{delaunay05_hyperbolicitytoricreal}.
Ayzenberg~\cite{ayzenberg16_toricmanifoldsover} gave a new proof,
combining the unimodular Gau\ss-Bonnet
theorem~\cite[Thm~4.1.8.]{hofmann18_threeinterestinglattice}
with the convex geometry of the N\'eron-Severi cone and
Chow ring computations.

Here, we present a new, purely combinatorial proof which generalizes
to higher dimensions, and which makes transparent where the lattice
structure and smoothness are used. The proof is set in the context of
(not necessarily rational) marked fans.

\begin{definition}
  A \emph{marked fan} is a fan $\fan$ together with a choice of
  generator $v(\rho) \in \rho$ for every ray $\rho \in \fan[1]$.
  The marking is said to be \emph{polytopal} if $\fan$ equals the
  collection of cones over the proper faces of the polytope
  $\conv(v(\rho) \suchthat \rho \in \fan[1])$.
  A rational fan is \emph{naturally marked} if for all $\rho$,
  $v(\rho) \in \rho \cap \Z^d$ is the primitive generator.
\end{definition}

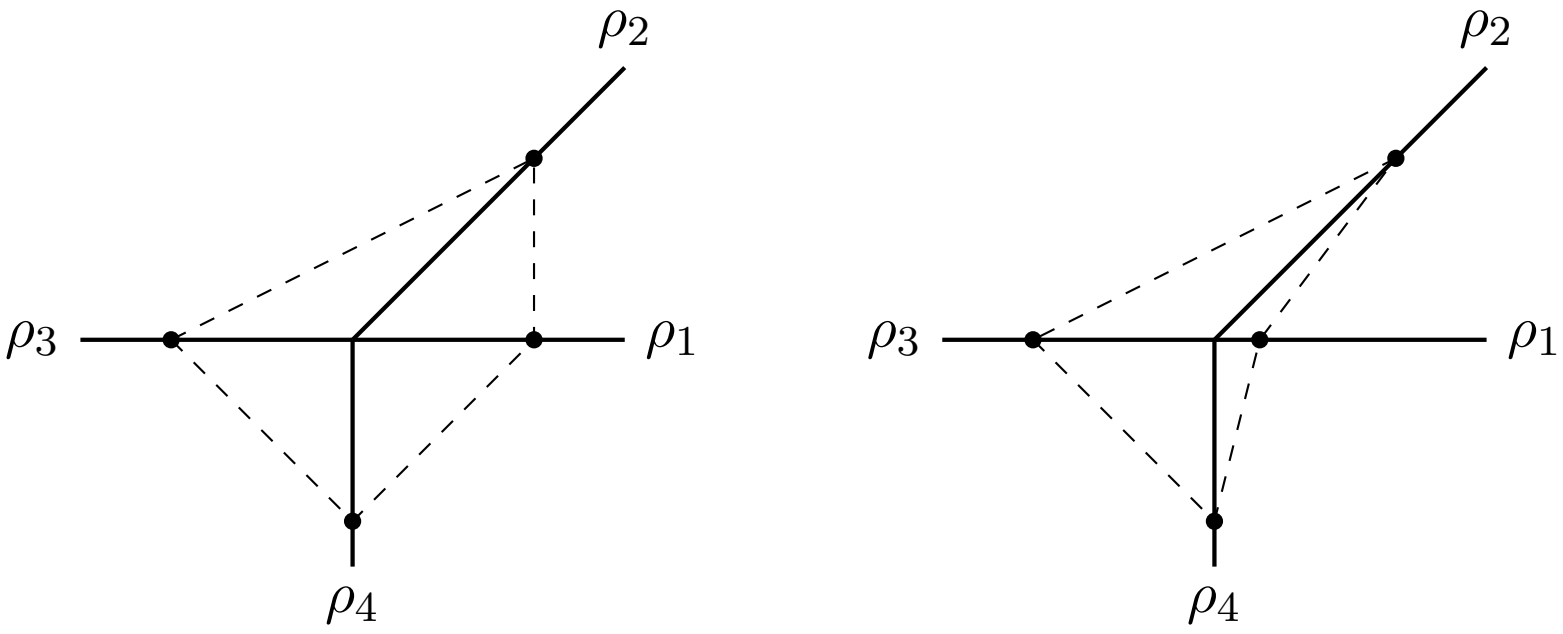
\begin{figure}[h]
    \centering
\begin{tikzpicture}[scale=.1]
%\tikzset{inner sep=+0pt, outer sep=+0pt}
\draw[thick] (48,-36)--(30,-36);
\node[left] at (30,-36) {$\rho_3$};
\draw[thick] (48,-36)--(66,-36);
\node[right] at (66,-36) {$\rho_1$};
\draw[thick] (48,-36)--(66,-18);
\node[above] at (66,-18) {$\rho_2$};
\draw[thick] (48,-36)--(48,-51);
\node[below] at (48,-51) {$\rho_4$};

\draw[thick] (105,-36)--(87,-36);
\node[left] at (87,-36) {$\rho_3$};
\draw[thick] (105,-36)--(123,-36);
\node[right] at (123,-36) {$\rho_1$};
\draw[thick] (105,-36)--(123,-18);
\node[above] at (123,-18) {$\rho_2$};
\draw[thick] (105,-36)--(105,-51);
\node[below] at (105,-51) {$\rho_4$};

\filldraw  (60,-24) circle [radius=.5];
\filldraw  (36,-36) circle [radius=.5];
\filldraw  (48,-48) circle [radius=.5];
\filldraw  (117,-24) circle [radius=.5];
\filldraw  (93,-36) circle [radius=.5];
\filldraw  (105,-48) circle [radius=.5];
\filldraw  (108,-36) circle [radius=.5];
\filldraw  (60,-36) circle [radius=.5];

\draw[dashed] (36,-36) -- (48, -48) -- (60, -36) -- (60, -24) -- cycle;
\draw[dashed] (93,-36) -- (105,-48) -- (108,-36) -- (117,-24) -- cycle;
\end{tikzpicture}
\caption{A polytopally marked fan and a non-polytopally marked fan.}
\label{fig:markedFans}
\end{figure}

For the remainder of this section, all fans are marked. When we write
a cone as the positive hull of generators, we tacitly assume that
these are the generators chosen by the marking.
An important tool in the analysis of complete unimodular fans are wall
relations, which appear prominently also in the context of toric
geometry, where the parameters $\mu_j$ below are the line Chern
numbers which characterize the normal bundle in the toric variety
$X_\fan$ of the curve corresponding to the wall
$\tau$~\cite{KonstantisSabatiniZoller}.
% \cite[???]{CoxLittleSchenckS11}.

\begin{definition} \label{def:curvature}
Given a (marked) codimension-one face $\tau = \cone(v_1, \ldots,
v_{d-1})$ (a \emph{wall}) of a complete fan $\fan$, there are two
rays $\cone(w_+)$ and $\cone(w_-)$ which together with $\tau$ span the
two full-dimensional cones of $\fan$ incident to $\tau$. Then there
is a linear relation
\begin{equation} \label{eq:wall-parameters}
\lambda_+w_+ + \lambda_-w_- = \sum_{j=1}^{d-1} \mu_j v_j
\end{equation}
with $\lambda_\pm > 0$ which is uniquely determined if we require, in
addition, that $\lambda_+ + \lambda_- = 2$.
With this notation, we define the \emph{curvature} of the marked fan
$\fan$ at $\tau$ as
\begin{equation*}
  \label{eq:curvature}
  \curvature{\tau} := 2 - \sum_{j=1}^{d-1} \mu_j \,.
\end{equation*}
In this situation, we say the wall $\tau$ of the marked fan $\fan$
is \emph{convex} if its curvature is positive.
% $\curvature{\tau} > 0$.
% we call it \emph{flat} if $\curvature{\tau} = 0$ and concave if
% $\curvature{\tau} < 0.
\end{definition}

In Figure~\ref{fig:markedFans} on the left, we have
$v(\rho_1)+v(\rho_3) = 0$ so that $\curvature{\rho_2} =
\curvature{\rho_4} = 2$. Similarly, we compute $v(\rho_2)+v(\rho_4) =
v(\rho_1) = -v(\rho_3)$ so that $\curvature{\rho_1} = 1$ and
$\curvature{\rho_3} = 3$. 

For the marking on the right, we have
$\frac85v(\rho_1)+\frac25v(\rho_3) = 0$ so that $\curvature{\rho_2} =
\curvature{\rho_4} = 2$. And $v(\rho_2)+v(\rho_4) = 4v(\rho_1) =
-v(\rho_3)$ yields $\curvature{\rho_1} = -2$ and $\curvature{\rho_3} =
3$.

So all walls are convex with the exception of $\rho_1$ for the marking
on the right.

\begin{lemma} \label{lemma:convexWallExists}
  Every complete simplicial marked fan has a convex wall.
\end{lemma}

\begin{proof}
  Consider the function $\phi \colon \R^d \to \R$ that is
  linear on every closed cone of $\fan$, and which satisfies
  $\phi(v(\rho)) = 1$ for all $\rho \in \fan[1]$.
  Then $\phi$ is positive outside the origin and cannot be concave.
  With $\fan$ being complete, there must be a wall $\tau \in
  \fan[d-1]$ across which $\phi$ is
  convex. Via~\eqref{eq:wall-parameters} this translates to $\tau$
  being convex in the sense of Definition~\ref{def:curvature}.
\end{proof}

If $\fan$ is a naturally marked unimodular fan, then
$\lambda_+=\lambda_-=1$ and all $\mu_j$ are integers in the above
definition. When $\fan$ is moreover the normal fan of a smooth reflexive
polytope, then $\curvature{\tau}$ coincides with the lattice length of the edge
polar to $\tau$~\cite[Lemma~4.3.1]{hofmann18_threeinterestinglattice} which
in toric geometry is the anti-canonical degree of the curve
corresponding to $\tau$.

A \emph{circuit} is an inclusion-minimal linearly dependent set of
ray generators of our fan $\fan$. Such a vector configuration splits
as a disjoint union $C = C_+ \sqcup C_-$ according to the signs of the
coefficients in the unique linear dependence.
In a \emph{positive circuit}, $C_-$ is empty.

In Figure~\ref{fig:markedFans} we see the $(2,1)$ circuit
$\{v(\rho_2), v(\rho_4) \} \sqcup \{v(\rho_1)\}$ as well as two
positive circuits $\{v(\rho_1), v(\rho_3) \} \sqcup \emptyset $ and
$\{v(\rho_2), v(\rho_3), v(\rho_4) \} \sqcup \emptyset$.

If $C = C_+ \sqcup \emptyset$ is a positive circuit, there is a unique
complete fan $\bar C$ in $\Span C$ with rays generated by $C$.
If both $C_+$ and $C_-$ are non-empty, the vector configuration has
exactly two triangulations: in $\triang_+$ the unique minimal
non-face is $C_-$, and in $\triang_-$ the unique minimal non-face is
$C_+$.
The circuit $C$ \emph{supports a $(p,q)$-flip} if $\triang_+$ is a
subcomplex of $\fan$, and there is another simplicial fan $\fan'$
\begin{compactitem}
\item whose rays are rays of $\fan$,\footnote{This excludes $(p,1)$-flips.}
\item which has $\triang_-$ as a subcomplex,
\item which agrees with $\fan$ outside the star of $C_+$ in
  $\fan$, and
\item $|C_+|=p$, $|C_-|=q$. \smallskip
\end{compactitem}
For example, in a $(1,q)$-flip $\fan$ is the stellar subdivision of
$\fan'$ at $\cone C_-$.
% Conversely, a $(p,1)$-flip is a stellar subdivision which does not
% remove any walls of $\fan$.

The wall $\tau \in \fan[d-1]$ is \emph{flippable} in a $(p,q)$-flip
supported by $C = C_+ \sqcup C_-$ if 
$C_+ \subset \tau$, and
$C_- \cap \tau = \emptyset$.

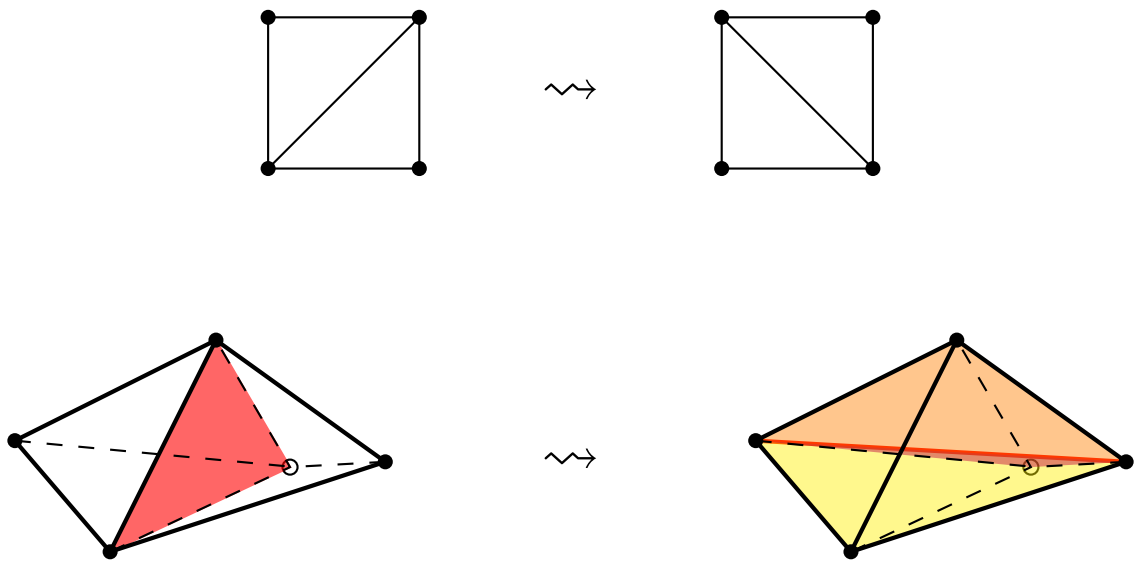
\begin{figure}[h]
\begin{tikzpicture}
    %2 2 flip
    \node [circle, inner sep = 1, black, fill] at (0, 0) {};
    \node [circle, inner sep = 1, black, fill] at (1, 0) {};
    \node [circle, inner sep = 1, black, fill] at (0, 1) {};
    \node [circle, inner sep = 1, black, fill] at (1, 1) {};
    \draw (0,0) to (1, 0) to (1, 1) to (0, 1) -- cycle; 
    \draw (0, 0) to (1, 1); 

    \node at (2, .5) {$\rightsquigarrow$};

    \node [circle, inner sep = 1, black, fill] at (3, 0) {};
    \node [circle, inner sep = 1, black, fill] at (4, 0) {};
    \node [circle, inner sep = 1, black, fill] at (3, 1) {};
    \node [circle, inner sep = 1, black, fill] at (4, 1) {};
    \draw (3,0) to (4, 0) to (4, 1) to (3, 1) -- cycle; 
    \draw (4, 0) to (3, 1); 
\end{tikzpicture}

\vspace*{1cm}

\begin{tikzpicture}[scale=.7]
    %wall
    \node [circle, inner sep = 1, draw=black, fill=white] at (1.7, .8) {};
    \filldraw[red,opacity=.6] (0, 0) -- (1,2) -- (1.7,.8) -- cycle;
    \node [circle, inner sep = 1, black, fill] at (0, 0) {};
    \node [circle, inner sep = 1, black, fill] at (1, 2) {};
    \draw[dashed] (0,0) -- (1.7, .8) -- (1,2);
    \draw[thick] (0,0) -- (1,2);

    %back vertex
    \node [circle, inner sep = 1, black, fill] at (-.9, 1.05) {};
    \draw[dashed] (-.9, 1.05) -- (1.75,.8);
    \draw[thick] (-.9, 1.05) -- (0,0);
    \draw[thick] (-.9, 1.05) -- (1,2);

    %front vertex
    \node [circle, inner sep = 1, black, fill] at (2.6, .85) {};
    \draw[thick] (2.6, .85) -- (1,2);
    \draw[dashed] (2.6, .85) -- (1.7, .8);
    \draw[thick] (2.6, .85) -- (0,0);

    \node at (4.35, .85) {$\rightsquigarrow$};

    %wall
    \node [circle, inner sep = 1, draw=black, fill=white] at (8.7, .8) {};
    \draw[thick,red] (6.1, 1.05) -- (9.6,.85);
    \fill [orange, opacity=.45] (6.1, 1.05) -- (9.6, .85) -- (8,2) {};
    
    \fill [yellow, opacity=.45] (6.1, 1.05) -- (9.6, .85) -- (7,0) {};
    
    \fill [purple, opacity=.45] (6.1, 1.05) -- (9.6, .85) -- (8.7,.8) {};
    \node [circle, inner sep = 1, black, fill] at (7, 0) {};
    \node [circle, inner sep = 1, black, fill] at (8, 2) {};
    \draw[dashed] (7,0) -- (8.7, .8) -- (8,2);
    \draw[thick] (7,0) -- (8,2);

    %back vertex
    \node [circle, inner sep = 1, black, fill] at (6.1, 1.05) {};
    \draw[dashed] (6.1, 1.05) -- (8.75,.8);
    \draw[thick] (6.1, 1.05) -- (7,0);
    \draw[thick] (6.1, 1.05) -- (8,2);

    %front vertex
    \node [circle, inner sep = 1, black, fill] at (9.6, .85) {};
    \draw[thick] (9.6, .85) -- (8,2);
    \draw[dashed] (9.6, .85) -- (8.7, .8);
    \draw[thick] (9.6, .85) -- (7,0);

\end{tikzpicture}
\caption{A $(2, 2)$-flip and a $(3, 1)$-flip.}
\label{fig:flips}
\end{figure}

With these notions at hand, our argument for
Theorem~\ref{thm:no-smooth-dodecahedron} splits into two
propositions. 

\begin{proposition}
  \label{thm:smooth-convex-flips}
  In a naturally marked complete unimodular fan, a flippable convex
  wall cannot be part of a flip of type $(p,2)$ for $p \ge 2$.
\end{proposition}

\begin{proof}
We start with a $(p,2)$ circuit $C = C_+ \sqcup C_- = \{v_1, \ldots,
v_p\} \sqcup \{w_1,w_2\}$ supporting a flip, and a wall $\tau =
\cone(v_1, \ldots, v_{d-1})$ containing $C_+$ and disjoint from
$C_-$.

Working in a naturally marked unimodular fan, the wall
relation~\eqref{eq:wall-parameters} reads
\begin{equation*}
w_+ + w_- = \sum_{j=1}^{d-1} \mu_j v_j
\end{equation*}
with all $\mu_j \in \Z$, $\mu_1, \ldots, \mu_q > 0$ and $\mu_{q+1} =
\ldots = \mu_{d-1} = 0$.
This implies $\sum_{j=1}^{d-1} \mu_j \ge q \ge 2$ and hence,
$\curvature{\tau} \le 0$. 
\end{proof}

% If $C = C_+ \sqcup \emptyset$ is a positive circuit, there is a
% unique complete fan $\bar C$ in $\Span C$ with rays generated by
% $C$.
As in~\cite[Def.~3.3.18]{CoxLittleSchenckS11} we say that $C$ splits a
fan $\fan$ if $\bar C$ is a subfan of $\fan$ and there is another
subfan $\bar \fan$ of $\fan$ so that
$\Span(\sigma) \cap \Span(\sigma') = \{0\}$ 
for all $\sigma \in \bar \fan$, $\sigma' \in \bar C$, and so that 
$\fan = \{ \sigma + \sigma'
\suchthat \sigma \in \bar \fan, \sigma' \in \bar C \}$.

\begin{proposition}
  \label{thm:convex-flips-exist}
  Every polytopal simplicial marked fan has a convex flippable wall or
  it is split by a positive circuit.
\end{proposition}

\begin{proof}
  Given a polytopal simplicial fan $\fan$ in $\R^d$, we work in the
  finite dimensional vector space of functions $\R^d \to \R$ that are
  linear on every closed cone of~$\fan$. The convex functions form a
  polyhedral cone in this space (projecting to the nef-cone of
  $X_\fan$), whose interior consists of the strictly convex functions
  on $\fan$ in the sense of~\cite[Def.~6.1.12]{CoxLittleSchenckS11}.
  The facets of this cone are characterized in
  \cite[Proposition~15.4.5]{CoxLittleSchenckS11} as corresponding to
  a flip or to a positive circuit splitting $\fan$.
  
  For the given marking $v \colon \fan[1] \to \R^d$, we denote by
  $\phi \colon \R^d \to \R$ the piecewise linear function
  % supported by $\fan$
  satisfying $\phi(v(\rho)) = 1$ for all $\rho \in \fan[1]$.
  Similarly, fix a polytopal marking $v_0 \colon \fan[1] \to \R^d$
  with corresponding piecewise linear function $\phi_0 \colon
  \R^d \to \R$. All walls are convex with respect to $v_0$, and
  $\phi_0$ is strictly convex on $\fan$.
  % in the sense of~\cite[Def.~6.1.12]{CoxLittleSchenckS11}.

  By Lemma~\ref{lemma:convexWallExists} there is a minimal $\lambda_0
  > 0$ so that $\phi_0 - \lambda \phi$ is not convex for $\lambda >
  \lambda_0$. Then, the function $\phi_0 - \lambda_0 \phi$ belongs to
  a facet of the nef cone, and it is linear across some wall $\tau
  \in \fan[d-1]$. This implies that $\tau$ is convex for the marking
  $v$.
  
  Applying~\cite[Proposition~15.4.5]{CoxLittleSchenckS11}, we see that
  either $\tau$ is flippable or, in the ``fibering case'', there is a
  positive circuit splitting $\fan$.
\end{proof}

\begin{proof}[Proof of Theorem~\ref{thm:no-smooth-dodecahedron}]
  Let $P \subset \R^3$ be a smooth polytope with naturally marked
  normal fan $\fan$. If there is a convex flippable wall,
  Proposition~\ref{thm:smooth-convex-flips} leaves only a $(1,2)$-flip
  (corresponding to a quadrilateral in $P$) or a $(1,3)$-flip
  (corresponding to a triangle in $P$).

  If $\fan$ is split by a positive circuit, $P$ is combinatorially a
  product of a segment and a polygon which implies many
  quadrilaterals.
\end{proof}

\section{The classification algorithm}
\label{sec:algorithm}
We describe our algorithm for classifying smooth
$3$-polytopes with up to $n$ lattice
points. Section~\ref{sec:algorithm-description} describes the
algorithm in mathematical terms, showing that it terminates and
produces the desired output. In Section~\ref{sec:implementation} we
provide implementation details, such as packages and databases used,
and we explain various optimizations.

\subsection{Algorithm Description}
\label{sec:algorithm-description}
The algorithm constructs a smooth $3$-po\-ly\-tope $P$ from the dual
of its boundary complex--a planar triangulation $T$, as discussed in
Section \ref{sec:face lattices}. For an arbitrary
smooth $3$-polytope $P$, we produce it by gluing together smooth $2$-polytopes as its facets. 

To rigorize this gluing, we use \textit{lattice polytopal complexes} as defined by Gubeladze \cite{gubeladze22}. 

\begin{definition} \label{def:lattice-polytopal-complex}
    A \textit{lattice polytopal complex} is a polytopal complex (see Definition \ref{def:polytopal-complex}) $\mathcal{C}$ together with a family of affine lattices 

    $$\mathbb\Lambda = \{\Lambda_P \subset \text{Aff}(P) \mid P \in \mathcal{C} \}$$

    such that 
    \begin{itemize} 
        \item Every polytope $P$ is a $\Lambda_P$-polytope
        \item $\Lambda_P \cap \text{Aff}(P \cap Q) = \Lambda_Q \cap \text{Aff}(P \cap Q)$ for all $P, Q \in \mathcal{C}$
    \end{itemize}
    We refer to the lattice polytopal complex as $(\mathcal{C}, \mathbb\Lambda)$ and further say that $(\mathcal{C}, \mathbb\Lambda)$ is a \textit{smooth lattice polytopal complex} if each $P$ is a smooth polytope in $\Lambda_P$. 
\end{definition}

\begin{example} \label{example:boundary smooth lattice polytopal complex}
  Let $P$ be a smooth $3$-polytope. Let $\mathcal{C}$ be its boundary
  complex, and for $P \in \mathcal{C}$ denote $\Lambda_P \coloneq
  \text{Aff}(P) \cap \Z^3$ and $\mathbb\Lambda \coloneq \{\Lambda_P
  \subset \text{Aff}(P) \mid P \in \mathcal{C}\}$.
  Then the pair $(\mathcal{C}, \mathbb\Lambda)$ is a smooth lattice
  polytopal complex.
\end{example}

We attain a smooth $3$-polytope $P$ via
iterating over possible smooth lattice polytopal complexes. The
algorithm % consists of two key steps:
demonstrates two key facts:
\begin{enumerate} 
\item The boundary smooth lattice polytopal complex as in
  Example~\ref{example:boundary smooth lattice polytopal complex}
  ``knows'' the original smooth polytope $P$, in the sense that $P$
  can be recovered from it algorithmically
  (cf.~Proposition~\ref{prop:output-is-unique}).
\item For a given lattice point bound $n$, all possible such
  % boundary smooth lattice polytopal
  complexes coming from smooth polytopes with
  $\leq n$ lattice points can be generated algorithmically
  (cf.~Theorem~\ref{thm:algorithm-works} and its proof).
\end{enumerate}

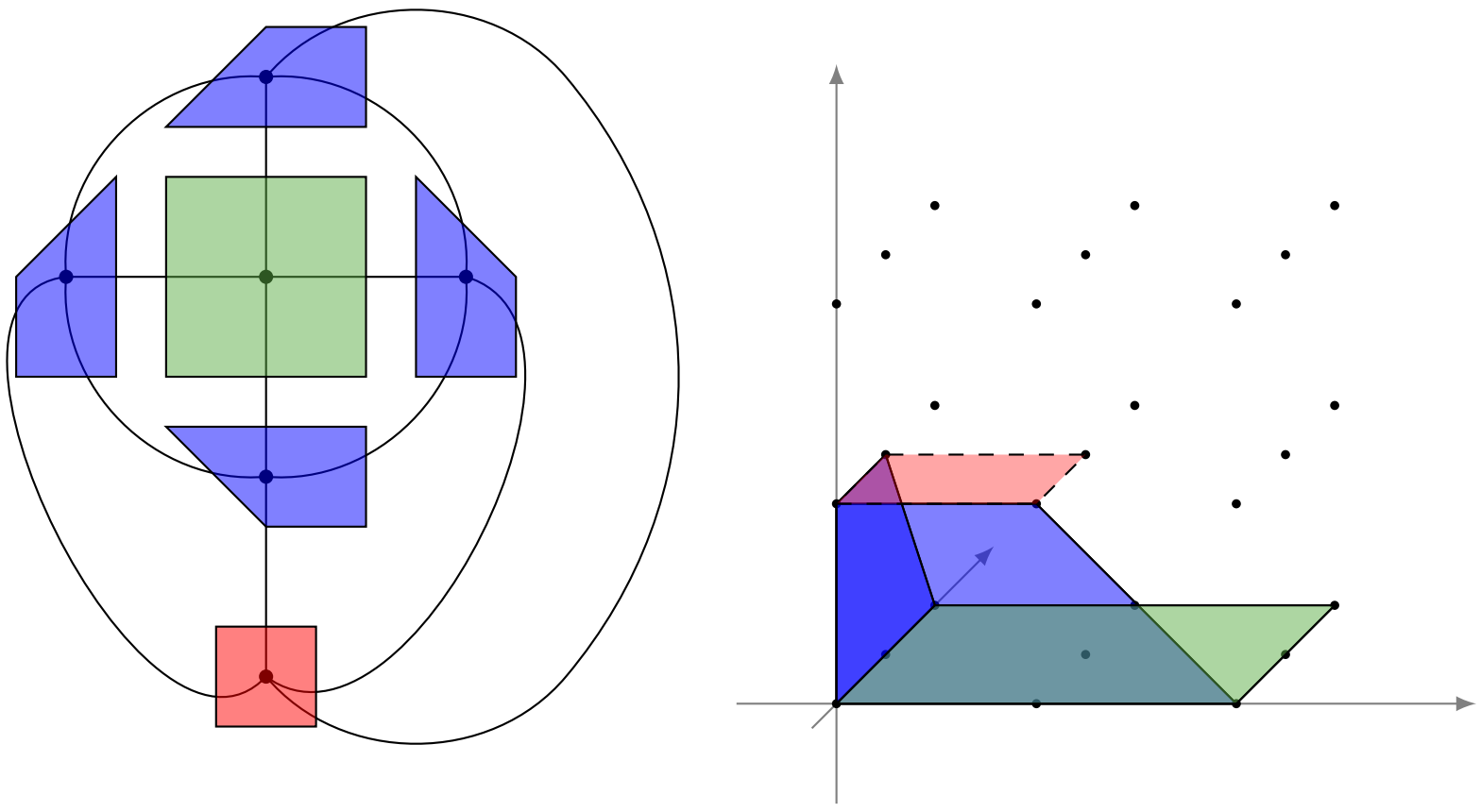
\begin{figure}[h]
    \centering
    \begin{tikzpicture}[scale = .70]

        \node [circle, inner sep = 1, black, fill] at (8, 0) {};
        \node [circle, inner sep = 1, black, fill] at (8, 2) {};
        \node [circle, inner sep = 1, black, fill] at (8, 4) {};
        \node [circle, inner sep = 1, black, fill] at (8, 6) {};
        \node [circle, inner sep = 1, black, fill] at (6, 4) {};
        \node [circle, inner sep = 1, black, fill] at (10, 4) {};

        \draw (8, 0) to (8, 2);
        \draw (8, 2) to (8, 4);
        \draw (8, 4) to (8, 6);
        \draw (8, 4) to (6, 4);
        \draw (8, 4) to (10, 4);

        \draw (8, 2) to [bend right = 50] (10, 4);
        \draw (8, 2) to [bend left = 50] (6, 4);

        \draw (8, 6) to [bend left = 50] (10, 4);
        \draw (8, 6) to [bend right = 50] (6, 4);

        \draw (8, 0) to [bend right = 100] (10, 4);
        \draw (8, 0) to [bend left = 110] (6, 4);
        \draw (8, 0) to [bend right = 50] (11, 0) to  [bend right = 40] (11, 6) to [bend right = 50] (8, 6);

        \draw [fill = greeo, fill opacity = .5] (7, 3) -- (9, 3) -- (9, 5) -- (7, 5) -- cycle;
        \draw [fill = blue, fill opacity = .5] (7, 5.5) -- (9, 5.5) -- (9, 6.5) -- (8, 6.5) -- cycle;
        \draw [fill = blue, fill opacity = .5] (9.5, 3) -- (9.5, 5) -- (10.5, 4) -- (10.5, 3) -- cycle; 
        \draw [fill = blue, fill opacity = .5] (7, 2.5) -- (9, 2.5) -- (9, 1.5) -- (8, 1.5) -- cycle;
        \draw [fill = blue, fill opacity = .5] (6.5, 3) -- (6.5, 5) -- (5.5, 4) -- (5.5, 3) -- cycle;
        \draw [fill = red, fill opacity = .5] (7.5, -.5) -- (8.5, -.5) -- (8.5, .5) -- (7.5, .5) -- cycle;
    \end{tikzpicture}
    \begin{tikzpicture}[line join=bevel,z=7, scale = 1.4]
            \coordinate (Origin)   at (0,0, 0);
            \coordinate (XAxisMin) at (-.5,0, 0);
            \coordinate (XAxisMax) at (3.2,0, 0);
            \coordinate (YAxisMin) at (0,-.5, 0);
            \coordinate (YAxisMax) at (0,3.2, 0);
            \coordinate (ZAxisMin) at (0, 0, -.5);
            \coordinate (ZAxisMax) at (0, 0, 3.2);
            
        \draw [thin, gray,-latex] (XAxisMin) -- (XAxisMax);% Draw x axis
        \draw [thin, gray,-latex] (YAxisMin) -- (YAxisMax);% Draw y axis
        \draw [thin, gray,-latex] (ZAxisMin) -- (ZAxisMax);% Draw z axis

        \foreach \x in {0,1,2}{% Two indices running over each
            \foreach \y in {0,1,2}{% node on the grid we have drawn 
                \foreach \z in {0,1, 2}{
                    \node[draw,circle,inner sep=.5pt,fill] at (\x,\y, \z) {};
                }
            }
        }

        \coordinate (A) at (0, 0, 0);
        \coordinate (B) at (2, 0, 0);
        \coordinate (C) at (0, 1, 0);
        \coordinate (D) at (0, 0, 2);
        \coordinate (E) at (2, 0, 2);
        \coordinate (F) at (1, 1, 0);
        \coordinate (G) at (0, 1, 1);
        %front face
        \draw (A) to (B);
        \draw (A) to (C);
        \draw (C) to (F);
        \draw (F) to (B);
        \draw [fill = blue, fill opacity = .5] (A) to (C) to (F) to (B) -- cycle;
        
        %bottom face
        \draw (A) to (D);
        \draw (D) to (E);
        \draw (E) to (B);
        \draw [fill = greeo, fill opacity = .5] (A) to (D) to (E) to (B) -- cycle;

        %left face
        \draw (C) to (G);
        \draw (G) to (D);
        \draw [fill = blue, fill opacity = .5] (A) to (C) to (G) to (D) -- cycle; 
        %\draw[dashed] (B) to (D);
        %\draw[dashed] (C) to (D);
        %\draw[opacity = .5, fill=greeo] (A) -- (B) -- (C) -- cycle;

        %top face
        \draw [dashed, fill = red, fill opacity = .35] (C) to (F) to (1, 1, 1) to (G) -- cycle;
        
        \end{tikzpicture}
    \cprotect\caption{Associating smooth polygons to the vertices of a planar triangulation. The object on the left is a \textit{smooth lattice polytopal complex} as defined in Definition \ref{def:lattice-polytopal-complex}. 
    %The algorithm chooses smooth polygons such that glued edges have the same lattice length. 
    The resulting smooth polytope $P$ outputted by \verb|build_polytope| can then be constructed as on the right. Note that the embedding of the red face is determined by its previous neighbors in the ordering.}
    \label{fig:algorithm}
\end{figure}

Fact (1) is implemented in the \verb|build_polytope| function, which,
given a
% triangulation $T$, outputs those smooth $3$-polytopes $P$ with $\leq
% n$ lattice points for which there exists
a smooth lattice polygonal complex $(\mathcal{C}, \mathbb\Lambda)$
dual to a planar triangulation, attempts to produce a smooth polytope
$P$ such that the boundary of $P$ is $(\mathcal{C}, \mathbb\Lambda)$. 
%As in Figure \ref{fig:alg step one}, we first associate to every
%vertex $v$ of $T$ a smooth polygon such that glued edges have
%matching lattice lengths.
Having determined the face structure and moreover the facets of
our polytope $P$ as lattice polygons, it only remains to close up the
net of smooth polygons into a smooth $3$-polytope.

First fix a ordering $F_1, F_2, ..., F_{n}$ on the facets (the
vertices of the triangulation) such that for $i \ge 3$
% $F_1, F_2, F_3$ share a vertex and for every $F_i$
there are $j,k < i$ so that $F_i, F_j, F_k$ share a vertex. 
This is a shelling of the triangulation, which exists by Steinitz'
Theorem together with Bruggesser-Mani~\cite{bruggessermani71}.

% $F_{i-1}, F_{i-2}$.
% Dually, this corresponds to an
% ordering $F_1, ..., F_{n}$ on the facets of the smooth $3$-polytope
% such that the first three meet at a vertex $w$, and every facet
% thereafter has shares an edge with the two previous facets.

Put $F_1, F_2, F_3$ into standard position (recall Definition \ref{def:standard-position}) with respect to their shared  
vertex, inside the $xy$-, $yz$-, and $xz$-planes, respectively, so that
the edge $F_1 \cap F_2$ lies on the $y$-axis, $F_2 \cap F_3$ on the
$z$-axis, and $F_1 \cap F_3$ on the $x$-axis.
In Figure \ref{fig:algorithm} these are the green square and its two
blue neighbors. By the choice of our ordering, the embedding of $F_i$
is fully determined by the embedding of the previous $F_j$'s--an affine linear map $\R^2 \to \R^3$ is identified by where it
sends three affinely independent points. Embedding $F_i$ is visualized
by the red face in Figure~\ref{fig:algorithm}. However, it might not
necessarily be valid--we check if the new vertices agree with the
vertices produced thus far. When it does, we continue with building
the polytope.

The following pseudo-code describes the \verb|build_polytope| function. 
\begin{lstlisting}
Input: 
    -Planar triangulation $T$ with
    ordered vertices $v_1, v_2, ... v_n$
    -Associated smooth polygons $F_1, F_2, ... F_n$ 
Output: 
    -Smooth 3-polytopes with $\leq n$ lattice points
    and dual boundary complex $T$

V = $\emptyset$
# Embed first three faces
embed $F_1, F_2, F_3$ in the $xy-, yz-, xz-$planes, resp.
record vertices of $F_1, F_2, F_3$ in V
# Embedding the rest of the faces
for i in 4:n
    embed $F_i$, according to $F_{i-1}, F_{i-2}$

    record vertices of $F_i$ as new_V
    if (new_V agree with V)
        merge new_V into V
        if i == n
            return V
    else
        break # Breaks the loop
        # This smooth polytopal lattice complex 
        # does not produce a smooth $3$-polytope
\end{lstlisting}

This following Proposition captures the previous discussion of the
embedding being fully determined.
\begin{proposition} \label{prop:output-is-unique}
  Let $(\mathcal{C}, \mathbb\Lambda)$ be the boundary lattice
  polytopal complex of $P$, and let $T$ be the planar triangulation
  dual to $\mathcal{C}$. For this input, \verb|build_polytope|
  produces at most one smooth polytope.
\end{proposition}

In other words, in the algorithm presented, no branching occurs--every step is deterministic.

\begin{theorem} \label{thm:algorithm-works}
    Let $n \in \mathbb{Z} _{\geq 0}$. There exists a terminating algorithm which produces all the smooth $3$-polytopes with $\leq n$ lattice points. 
\end{theorem}
\begin{proof}
    We simply need to show that, on sufficiently large (finite) input, the \verb|build_polytope| function will produce all desired smooth $3$-polytopes. The faces of a triangulation correspond to vertices of the final lattice polytope, so we examine all planar triangulations with $\leq n$ triangles. Such planar triangulations can be computed explicitly \cite{plantri}. Given a lattice polytopal complex $(\mathcal{C}, \mathbb\Lambda)$, every lattice point of a facet $F \in \mathcal{C}$ is also a lattice point of the output of \texttt{build\_polytope}, so we could--in a brute-force, overkill way--take all smooth lattice polytopal complexes such that each smooth polygon $P \in \mathcal{C}$ has at most $n$ lattice points. 

    As there are finitely many such smooth polygons \cite{bogart15_finitelymanysmooth}, we are thus interested in finitely-many lattice polytopal complexes. By Proposition \ref{prop:output-is-unique} we see that running \verb|build_polytope| on all such polytopal complexes yields all smooth 3-polytopes with $\leq n$ lattice points. 
\end{proof}

\begin{remark}
    In principle, the output contains duplicates, as well as smooth $3$-polytopes exceeding the bound of $n$ lattice points. We optimize the presented algorithm and also post-process the output; see the details in Section~\ref{sec:implementation}. 
\end{remark}

The algorithm's feasibility also yields an alternative proof of Theorem \ref{thm:finitely-many} in dimension $3$. 
\begin{corollary}
    Let $n \in \mathbb{Z} _{\geq 0}$. Up to unimodular equivalence, there exist finitely many smooth $3$-polytopes with $\leq n$ lattice points. 
\end{corollary}
\subsection{Implementation details}
\label{sec:implementation}
We discuss the details of our algorithm implementation. The source code can be found at the GitHub repository \href{https://github.com/krhuang/SmoothGeneration}{SmoothGeneration}. We implement the algorithm in \verb|C++| and post-process via \verb|polymake| \cite{PolymakeCitation2014}. 
\subsubsection{Packages \& data bases}
\label{sec:packages}
Our implementation takes advantage of several preexisting packages and databases for its functionality. We extend our gratitude to their maintainers both for their open-source distribution and for their thorough documentation. 

\cprotect\paragraph{\verb|plantri| \textit{Triangulations}} Planar triangulations come from the software \verb|plantri| \cite{plantri}. Written in \verb|C|, \verb|plantri| is the fastest isomorph-free generator of various classes of planar graphs. It comes with many custom options--pertinent to our applications are convex $3$-polytopes, allowing orientation-reversing isomorphisms, and external custom filters (see \cite[Section 6]{plantri}). 

Triangulations are outputted in PLANAR CODE format, as a series of bytes. Note that vertices of the graph are given integer labels starting at $1$. 

\begin{figure}[h]
    \centering
    6 2 4 5 3 0 1 3 6 4 0 6 2 1 5 0 6 5 1 2 0 1 4 6 3 0 2 3 5 4 0
    \\[6pt]
    \begin{tikzpicture}
        \node[shape = circle, draw = black] (0) at (2,2) {1};
        \node[shape = circle, draw = black] (1) at (4,2.5) {2};
        \node[shape = circle, draw = black] (2) at (2.2,4) {3};
        \node[shape = circle, draw = black] (3) at (1.9, 0) {4};
        \node[shape = circle, draw = black] (4) at (0,1.5) {5};
        \node[shape = circle, draw = black] (5) at (5,5) {6};

        \path [-] (0) edge node {} (1);
        \path [-] (0) edge node {} (2);
        \path [-] (0) edge node {} (3);
        \path [-] (0) edge node {} (4);
        \path [-] (1) edge node {} (2);
        \path [-] (1) edge node {} (3);
        \path [-] (1) edge node {} (5);
        \path [-] (2) edge node {} (5);
        \path [-] (2) edge node {} (4);
        \draw[-] (3) to [bend right=40] (5);
        \path [-] (3) edge node {} (4);
        \draw[-] (4) to [bend left=60] (5);

    \end{tikzpicture}
    \cprotect\caption{An example PLANAR CODE triangulation. The associated smooth polytope has the same combinatorial type as the cube}
    \label{fig:planar code}
\end{figure}
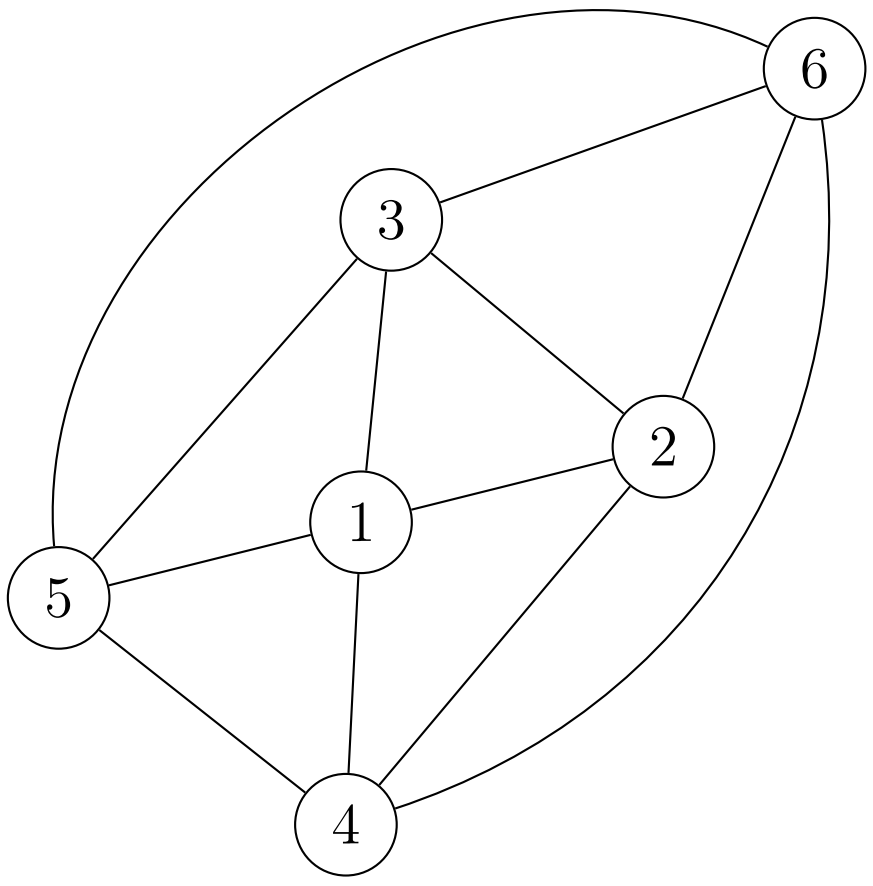

The first integer $6$ denotes the number of vertices. From then on, the incidences of each vertex are given in clockwise order, with $0$s denoting the end of the vertex. 

\verb|plantri| outputs graph codes almost as fast as they can be read. The below Table~\ref{fig:plantri computation table} is a table of 3-connected planar triangulation counts. Note the enumerative connection with the $f$-vectors discussed in the proof of Lemma~\ref{lemma:lattice-point-bound}. 

\begin{table}[h]
    \centering
\begin{verbatim}
  3-connected planar triangulations.

   nv  ne  nf            all            O-P  
             W
    4   6   4 |              1              1
    5   9   6 |              1              1
    6  12   8 |              2              2
    7  15  10 |              5              6
    8  18  12 |             14             17
    9  21  14 |             50             73
   10  24  16 |            233            389
   11  27  18 |           1249           2274
   12  30  20 |           7595          14502
   13  33  22 |          49566          97033
   14  36  24 |         339722         672781
   15  39  26 |        2406841        4792530
   16  42  28 |       17490241       34911786
   17  45  30 |      129664753      259106122
   18  48  32 |      977526957     1954315346
   19  51  34 |     7475907149    14949368524
   20  54  36 |    57896349553   115784496932
   21  57  38 |   453382272049   906736988527
   22  60  40 |  3585853662949  7171613842488
   23  63  42 | 28615703421545 57231089062625
\end{verbatim}
    \bigskip
    
    \cprotect\caption{Computed enumerations of 3-connected planar
      triangulations by \verb|plantri|. Given \verb|nv| vertices, the
      number of edges and faces are determined via the Euler
      characteristic.}
    \label{fig:plantri computation table}
  \end{table}
  
\paragraph{\textit{Bohnert and Springer's Database of lattice polygons}}
Bohnert and Springer recently re-implemented Koelman's algorithm (see
\cite{Koelman91}) in \texttt{julia}, producing a large database of
lattice polygons, without any smoothness assumption
\cite{BohnertSpringer24}. Using \verb|polymake|, we filtered it for
smooth polygons to be used in our algorithm.
As hollow polygons are easily classified, we already know that if a
smooth polygon has $5$ vertices, it necessarily has an interior
point. Table~\ref{fig:polygon_interior_point_count} shows the results
of extending this analysis, which assists us greatly in maintaining
lattice point minimums; see also Lemma~\ref{lemma:lattice-point-bound}
and the discussion in Section~\ref{sec:speedups}.

\begin{table}[h]
    \centering
    \begin{tabular}{c|c}
     \texttt{\#} vertices &  min. \texttt{\#} interior lattice points\\
     3 & 0 \\
     4 & 0 \\
     5 & 1 \\
     6 & 1 \\
     7 & 4 \\
     8 & 4 \\
     9 & 7 \\
     10 & 10 \\
     11 & 17 \\
     12 & 19 \\
    \end{tabular}
    \bigskip
    \caption{A table recording the minimum number of interior lattice
      points for each some vertex counts, of the smooth polygons
      extracted from Bohnert and Springer's database
      \cite{BohnertSpringer24}. The minimum number of interior points
      grows quickly with the number of vertices--see
      \cite{Olszewska06}.}
    \label{fig:polygon_interior_point_count}
\end{table}

\cprotect\paragraph{\verb|Polymake|}
%LattE Machiato, etc
We utilize the \verb|polymake| system to analyze the outputted lattice polytopes \cite{PolymakeCitation2014}. For convenience we interface with \verb|polymake| via the \verb|polymake.jl| package \cite{polymake.jl}--the source code is included in the GitHub repository as a Jupyter notebook. \verb|polymake| implements state-of-the-art algorithms and interfaces with other computational software such as the \verb|Parma Polyhedral Library| \cite{PPLconvexgeometrylibrary}, \verb|libnormaliz| \cite{Bruns2010IntroductionTN}, \verb|4ti2| \cite{4ti2}, and \verb|LattE| and \verb|LattE macchiato| \cite{LattEcitation, LattEMacchiato}|. Together with its own implementations, \verb|polymake| is adept at computing lattice equivalence and various properties of lattice polytopes, such as lattice points, interior lattice points, reflexivity, smoothness, Ehrhart polynomials, $h^*$-vectors, as well as algebra-geometric properties of associated toric varieties.  

\subsubsection{Data structures/Precomputation}
\label{sec:data-structures}
The code features several global variables and objects, outlined in the following table. 

% \kyle{this bleeds over}

\begin{table}[h] \label{Global Objects Code Glossary}
    \begin{tabular}{l|l}
        \verb|helper_matrix_functions.h| & Functions for matrix operations \\
         \verb|MAX_LATTICE_POINTS| & Bounds the value $L(P)$ of output\\
         \verb|Triangulation| & Object representing a triangulation\\
         \verb|Smooth_Polygon| & Object representing a smooth polygon\\
         \verb|Smooth_Polygon_DB| & Database of Smooth Polygons\\
    \end{tabular}
    \bigskip
    \caption{Code Glossary}
    \label{tab:code glossary}
\end{table}

\verb|Smooth_Polygon| is an object class representing a smooth polygon, read from Bohnert and Springer's database \cite{BohnertSpringer24}. Such smooth polygons are put into standard position (recall Definition \ref{def:standard-position}), with their vertices given in clockwise order, starting from $(0, 0)$. While not originally given to us in this fashion, doing so is easy with the Jarvis march algorithm \cite{jarvismarchalgorithm73}. Additionally, their clockwise edge lengths are recorded, then the polygons (and mirrored copies) are put into \verb|Smooth_Polygon_DB|, a key-value dictionary from tuples of integers to sets of \texttt{Smooth\_Polygon}s; see Section \ref{sec:precomputation} for more details. Using a dictionary avoids duplicate entries--for example, the reflection of $\Delta_2$ as well as its rotations all have identical coordinates. 

The \verb|Triangulation| class represents a triangulation, with vertices given labels $(0, ..., n-1)$ and adjacencies given in clockwise order. Such triangulations are given to us by the software \verb|plantri|. \verb|build_polytopes| is a member function of such triangulations--with no cross-interaction between cases--this minimizes memory overhead and also enables parallelization. 

\subsubsection{Precomputation}
\label{sec:precomputation}
For efficiency, our algorithm performs several precomputations, which take negligible time. 

\paragraph{\textit{Precomputations on Bohnert and Springer's database}} We first perform the \verb|Jarvis March| algorithm \cite{jarvismarchalgorithm73}, a fast, two-dimensional convex hull algorithm, on the polygons from Bohnert and Springer's database. This puts the polygons in clockwise order, which we can then embed in standard position. For convenience, we also flip and rotate the polygons--when this results in a different smooth polygon, we add it to the database. Thus, when running the \verb|build_polytopes| function, we can query \verb|Smooth_Poly_DB| with a tuple of integer lengths, and it returns all smooth polygons whose clockwise edge-lengths match that tuple. 

\paragraph{\textit{Precomputations on Triangulations}}
We run several \verb|Triangulation| member functions before running \texttt{build\_polytopes} on a \verb|Triangulation| object:
\begin{verbatim}
compute_a_shelling();
rotate_adjacencies();
compute_shelling_inverse();
invert_shelling();
\end{verbatim}

\verb|compute_a_shelling| computes an ordering $v_1, ..., v_n$ of the vertices of our triangulation, so that $v_i, v_{i+1}, v_{i+2}$ form a triangle, for $1 \leq i \leq n-2$; see Section \ref{sec:algorithm-description}. Then, we rotate the adjacencies of the triangulation so that its first and last neighbor are the two previous vertices in the shelling order. Afterwards, \verb|compute_shelling_inverse| and \verb|invert_shelling| relabel everything so that $0, 1, ..., n-1$ is a valid ordering, simplifying the overhead of \verb|build_polytopes|. 

\subsubsection{Optimizations}{}
\label{sec:speedups}
We optimize the pseudo-code presented in Section \ref{sec:algorithm-description} in several ways to reduce the computation time needed. Our original presentation was designed to be understood by the reader familiar with discrete geometry, but contains redundant operations. Instead of starting with a triangulation and an admissible assignemnt of smooth polygons, the computation runs much faster if choose polygons dynamically while embedding facets.
%this speedup is analogous to the difference between recursive and dynamic \computation. 

Throughout the algorithm, we also maintain lattice point counts to minimize construction of large polytopes whose lattice points exceed our bound. 

To illustrate further, let $T$ be a triangulation input of \verb|build_polytopes|--we want to compute lattice point bounds for the polytopes $P$ for which $T$ is the boundary complex of $P$. From the triangulation alone, we can already compute good lattice point counts, as in Lemma~\ref{lemma:lattice-point-bound}. Firstly, the triangulation sees the number of vertices $P$ has--by duality, this is the number of triangles in $T$. Moreover, the lattice point minimums of Table~\ref{fig:polygon_interior_point_count} guarantee lattice points of the output polytope. As we run \verb|build_polytopes| on $T$, we replace these facet-interior lattice point minimums with their actual interior lattice point counts to update our bounds. 

As such, it occurs often that a triangulation $T$, especially a larger triangulation, might not even enter the \verb|build_polytopes| function at all, or terminate very early, avoiding unnecessary computations. Additionally, these lattice point minimums help bound the possible smooth polygon assignments, speeding up our algorithm. 
%This principle was also critically important to Lorenz's computation \cite{Haase_2010, Lorenz2010ClassificationOS}. 

\section{Preliminary Analysis} \label{sec:preliminary}
We checked all outputted smooth $3$-polytope for the IDP property, which they verify. Furthermore, joint work by Robert Lauff, Charles Zhang, and the second author developed \texttt{UniTriSat} \cite{HuangLauffZhang26}, a new \texttt{julia} package for checking lattice polytopes for (regular) unimodular triangulations, via SAT encoding--their algorithm verifies that all smooth $3$-polytopes with $\leq 50$ lattice points have even a \textit{regular unimodular triangulation}, a surprising result given the relative strength of a regular unimodular triangulation compared to the IDP property--see Proposition \ref{prop:hierarchy}.

However, using \texttt{UniTriSat} to check for a quadratic triangulation--a regular, flag, and unimodular triangulation, corresponding to a quadratic Gr\"{o}bner basis of the toric ideal \cite{sturmfels96}--did not terminate. Two teams recently implemented new algorithms for checking for quadratic triangulations--they simultaneously verify that the Fano matroid has no quadratic triangulation, disproving a particular strengthening of White's Conjecture \cite{DeLoeraFerroniMoralesRambau26} \cite{BackmanCheungLasonLiuMichalek26}.  Adapting their algorithms to analyze our generated smooth polytopes is work in progress. 

\subsection{Ehrhart negativity} \label{sec:ehrhart-negativity}
Bruns asked whether there exist smooth polytopes with negative Ehrhart coefficient \cite[Question 7.1]{bruns13_questcounterexamplestoric}, which was resolved by Castillo, Liu, Nill, and Paffenholz via chiselings of dilated unit cubes \cite{CastilloLiuNillPaffenholz18}. Their smallest example is obtained via iteratively chiseling the unit $3$-cube dilated by $3^4$--the resulting construction has $3^4 * 8 = 648$ \textit{vertices}. In contrast, we find small examples of smooth $3$-polytopes with negative Ehrhart coefficient, the smallest of which have $42$ lattice points. 

Let
$$P = \conv \begin{pmatrix}
  0 & 0 & 0 & 0 & 1 & 1 & 9 & 9 \\
  0 & 0 & 1 & 1 & 0 & 0 & 1 & 1 \\
  0 & 10 & 0 & 1 & 0 & 10 & 0 & 1
\end{pmatrix}.$$
Its Ehrhart polynomial is 
$$ehr_P(t) = 1 - \frac{t}{2} + 20t^2 + \frac{127}{6} t^3.$$
We observe that this example also has lattice width $1$. 

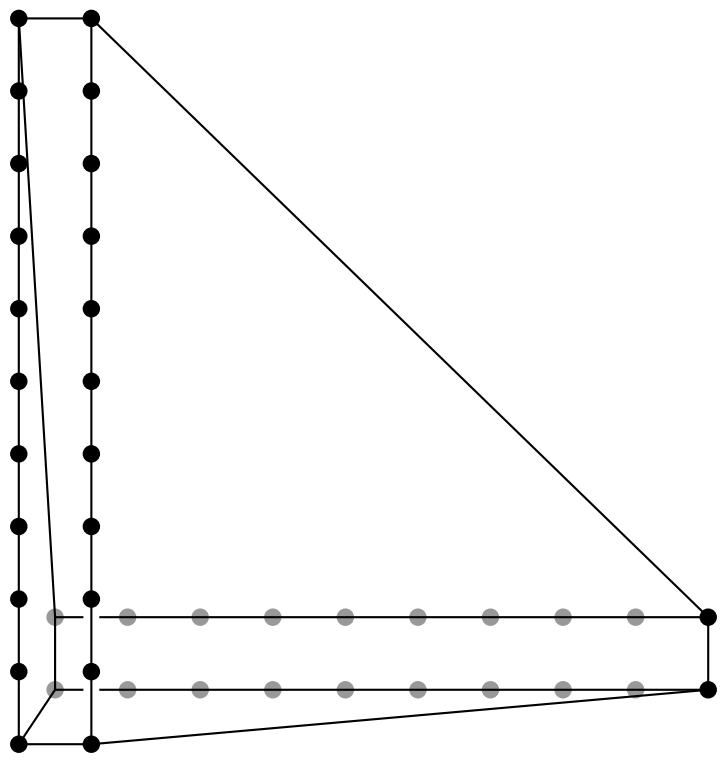
\begin{figure}[h]
  \centering
  \begin{tikzpicture}[scale=.12]
    \draw (2,3) -- (38,3) -- (38,7) -- (2,7) -- cycle;
    \draw[line width=3pt, white] (0,0) -- (4,0) -- (4,40) -- (0,40) -- cycle;
    \draw (0,0) -- (4,0) -- (4,40) -- (0,40) -- cycle;
    \draw (0,0) -- (2,3);
    \draw (4,0) -- (38,3);
    \draw (2,7) -- (0,40);
    \draw (38,7) -- (4,40);

    \foreach \x in {0,1}
    \foreach \y in {0,...,10}
    \draw[opacity = 1, fill = black]
    (4*\x,4*\y) circle[radius = 12pt];

    \draw[opacity = 1, fill = black] (38,3) circle[radius = 12pt];
    \draw[opacity = 1, fill = black] (38,7) circle[radius = 12pt];

    \foreach \x in {0,...,8}
    \foreach \y in {0,1}
    \draw[opacity = .4, fill = black]
    (4*\x+2,4*\y+3) circle[radius = 12pt];

%    \node (\x\y) at (4*\x,4*\y) {\pgfuseplotmark{*}};
%         \node[draw,shape = circle, inner sep = .5pt, fill, black] (pt) at (1, 1, 3) {};
   
  \end{tikzpicture}
  \caption{Smooth but not Ehrhart-positive}
  \label{fig:ehrhartnegative}
\end{figure}

\section{Future Directions} \label{sec:future}
Two natural questions arise at the end of our work. 

Firstly, can the computations be pushed father than $\leq 50$ lattice points? Our computations took about half a day on a laptop, so a large computational cluster could feasibly go farther. Furthermore, LLM capabilities have advanced greatly since our codebase was written--a modern LLM could either optimize the existing codebase or write a new codebase from scratch. However, we remark that reliance on planar triangulations from \texttt{plantri} is a major bottleneck, and simply optimizing our existing approach would likely only reach a bound of around $60$ lattice points, without a theoretical improvement to Proposition \ref{cor:practical-LP-bound}. 

Secondly, what about increasing the dimension? Here, the algorithm's reliance on planar triangulations from \texttt{plantri} prevent a generalization to higher dimensions. The second author is currently implementing a novel algorithm which circumvents usage of planar triangulations, allowing the generation of higher-dimensional smooth polytopes. 

%segmental fibration
\section*{LLM Usage Statement} \label{sec:LLM}
The bulk of the programming for this project occurred from June 2023-February 2024, without the usage of LLMs, as the second author's Master's Thesis. LLM capabilities have advanced greatly since then, and we estimate that models at the time of writing could implement the algorithm outlined in this paper, unsupervised. However, we also expect that even a highly optimized codebase could not reach much farther than $60$ lattice points--see the remarks in Section \ref{sec:future}. We did not use LLMs for math or writing. 
\bigskip

\AtNextBibliography{\small}
\printbibliography

@book{hartshorne77,
    AUTHOR = {Robin Hartshorne},
    TITLE = {Algebraic Geometry},
    PUBLISHER = {Springer New York, NY},
    YEAR = {1977},
    ISBN = {978-0-387-90244-9},
    SERIES = {Graduate Texts in Mathematics},
    DOI = {10.1007/978-1-4757-3849-0}
}

@InCollection{sturmfels95,
  booktitle={Algebraic Geometry Santa Cruz 1995, Proc. Sympos Pure Math},
  author = {Bernd Sturmfels},
  title={Equations defining toric varieties},
  publisher={Amer. Math. Soc.},
  year = {1997},
  pages = {437-449},
  issue = {62}
}

@article{cottonwoodproblems05,
title = "Problems from the Cottonwood room",
author = "Matthias Beck and Beifang Chen and Lenny Fukshansky and Christian Haase and Allen Knutson and Bruce Reznick and Sinai Robins and Achill Schurmann",
year = "2005",
language = "English",
journal = "Contemporary Mathematics",
issn = "0271-4132",
publisher = "American Mathematical Society",

}

@InCollection{Haase_2010,
  author    = {Christian Haase and Benjamin Lorenz and Andreas Paffenholz},
  booktitle = {Mathematical Software {\textendash} {ICMS} 2010},
  publisher = {Springer Berlin Heidelberg},
  title     = {Generating Smooth Lattice Polytopes},
  year      = {2010},
  pages     = {315--328},
  comment   = {Algorithm to compute equivalence classes of smooth polytopes with N lattice points in fixed dimension},
  doi       = {10.1007/978-3-642-15582-6_51}
}

@Article{bogart15_finitelymanysmooth,
  author    = {Tristram Bogart and Christian Haase and Milena Hering and Benjamin Lorenz and Benjamin Nill and Andreas Paffenholz and Günter Rote and Francisco Santos and Hal Schenck},
  journal   = {Israel Journal of Mathematics},
  title     = {Finitely many smooth d-polytopes with n lattice points},
  year      = {2015},
  month     = {mar},
  number    = {1},
  pages     = {301--329},
  volume    = {207},
  comment   = {There are finitely many smooth polytopes with N lattice points in fixed dimension (up to unimodular equivalence)
Classification for $d=3, N \leq 12$},
  doi       = {10.1007/s11856-015-1175-7},
  publisher = {Springer Science and Business Media {LLC}}
}

@InProceedings{polymake.jl,
author="Kaluba, Marek
and Lorenz, Benjamin
and Timme, Sascha",
editor="Bigatti, Anna Maria
and Carette, Jacques
and Davenport, James H.
and Joswig, Michael
and de Wolff, Timo",
title="Polymake.jl: A New Interface to polymake",
booktitle="Mathematical Software -- ICMS 2020",
year="2020",
publisher="Springer International Publishing",
address="Cham",
pages="377--385",
isbn="978-3-030-52200-1"
}

@Article{lundman12_classificationsmoothconvex,
  author    = {Anders Lundman},
  journal   = {Journal of Algebraic Combinatorics},
  title     = {A classification of smooth convex 3-polytopes with at most 16 lattice points},
  year      = {2012},
  month     = {mar},
  number    = {1},
  pages     = {139--165},
  volume    = {37},
  comment   = {There are 103 3-dimensional smooth polytopes with N \leq 16 lattice points},
  doi       = {10.1007/s10801-012-0363-3},
  publisher = {Springer Science and Business Media {LLC}},
}

@article{HuangLauffZhang26,
author = {Kyle Huang and Robert Lauff and Charles Zhang},
journal = {Séminaire Lotharingien de Combinatoire [electronic only]},
language = {eng},
publisher = {Universität Wien, Fakultät für Mathematik},
title = {UniTriSat: Unimodular Triangulations via SATISFIABILITY},
url = {https://www.mat.univie.ac.at/~slc/wpapers/FPSAC2026/54.pdf},
volume = {95B},
year = {2026},
}

@article{Olszewska06,
  title =	 {On the first unknown value of the function g(v)},
  journal =	 {Electronic Notes in Discrete Mathematics},
  volume =	 {24},
  pages =	 {181-185},
  year =	 {2006},
  note =	 {Fifth Cracow Conference on Graph Theory USTRON '06},
  issn =	 {1571-0653},
  doi =		 {https://doi.org/10.1016/j.endm.2006.06.040},
  url =
                  {https://www.sciencedirect.com/science/article/pii/S1571065306000308},
  author =	 {Daria Olszewska},
}

@book{HaasePaffenholzPiechnikSantosUnimodularTriangulations14,
author = {Haase, Christian and Paffenholz, Andreas and Piechnik, Lindsay and Santos, Francisco},
year = {2014},
month = {05},
pages = {},
title = {Existence of unimodular triangulations - positive results},
volume = {270},
series = {Memoirs of the American Mathematical Society},
doi = {10.1090/memo/1321},
publisher = {Providence: American Mathematical Society}
}

@misc{zenododatabasesmooth3polytopes,
  author = {Haase, Christian and Huang, Kyle},
  year = {2025},
  month = {09},
  title = {Smooth 3-polytopes with <= 50 lattice points},
  doi = {10.5281/zenodo.21793320},
  publisher = {Zenodo}
}

@Article{gretenkort90_existencecertainsmooth,
  author    = {Jörg Gretenkort and Peter Kleinschmidt and Bernd Sturmfels},
  journal   = {Discrete {\&} Computational Geometry},
  title     = {On the existence of certain smooth toric varieties},
  year      = {1990},
  month     = {jun},
  number    = {3},
  pages     = {255--262},
  volume    = {5},
  doi       = {10.1007/bf02187789},
  publisher = {Springer Science and Business Media {LLC}},
}

@incollection{ayzenberg16_toricmanifoldsover,
  author =	 {Ayzenberg, Anton},
  title =	 {Toric manifolds over 3-polytopes},
  booktitle =	 {Toric topology and polyhedral products},
  isbn =	 {978-3-031-57203-6; 978-3-031-57206-7;
                  978-3-031-57204-3},
  pages =	 {13--25},
  year =	 {2024},
  publisher =	 {Cham: Springer},
  language =	 {English},
  doi =		 {10.1007/978-3-031-57204-3_2},
  zbMATH =	 {7921281},
  Zbl =		 {1551.57044},
  eprint =	 {https://arxiv.org/abs/1607.03377}
}

@Article{delaunay05_hyperbolicitytoricreal,
  author    = {Claire Delaunay},
  journal   = {International Mathematics Research Notices},
  title     = {On hyperbolicity of toric real threefolds},
  year      = {2005},
  number    = {51},
  pages     = {3191--3201},
  volume    = {2005},
  doi       = {10.1155/imrn.2005.3191},
  publisher = {Oxford University Press ({OUP})},
}

@Misc{hofmann18_threeinterestinglattice,
  author =	 {Hofmann, Jan},
  title =	 {Three interesting lattice polytope problems},
  year =	 {2018},
  doi =		 {10.17169/REFUBIUM-10601},
  publisher =	 {Freie Universität Berlin},
}

@misc{KonstantisSabatiniZoller,
  title =	 {Finiteness and boundedness of positive monotone
                  Hamiltonian GKM$_3$ spaces},
  author =	 {Panagiotis Konstantis and Silvia Sabatini and
                  Leopold Zoller},
  year =	 {2026},
  eprint =	 {2606.28768},
  archivePrefix ={arXiv},
  primaryClass = {math.SG},
  url =		 {https://arxiv.org/abs/2606.28768},
}

@book{CoxLittleSchenckS11,
    author = {David A. Cox and John B. Little and Henry K. Schenck},
    title = {Toric Varieties},
    publisher = {American Mathematical Society},
    year = {2011},
    volume = {124},
    series = {Graduate Studies in Mathematics},
}

@article{Kleinschmidt87,
    author = {Peter Kleinschmidt},
    title = {A classification of toric varieties with few generators},
    journal = {aequationes mathematicae},
    year = {1988},
    pages = {254-266},
    volume = {35},
}

@Misc{bruns13_questcounterexamplestoric,
  author        = {Winfried Bruns},
  title         = {The quest for counterexamples in toric geometry},
  year          = {2013},
  archiveprefix = {arXiv},
  eprint        = {1110.1840},
  primaryclass  = {math.AG},
}

@article{HaaseHibiMaclagan07,
    author = {Christian Haase and Takayuki Hibi and Diane Maclagan},
    title = {Mini-Workshop: Projective Normality of Smooth Toric Varieties},
    journal = {Oberwolfach Report},
    volume = {4},
    year = {2007},
    doi = {10.14760/OWR-2007-39},
}

@book{Ziegler95LecturesonPolytopes,
    title={Lectures on Polytopes},
    author={Gunter M. Ziegler},
    year={1995},
    url={https://link.springer.com/book/10.1007/978-1-4613-8431-1},
    series={Graduate Texts in Mathematics},
    volume={152},
    publisher={Springer New York},
    ISBN={978-0-387-94329-9}
}

@inproceedings{Bruns2010IntroductionTN,
  title={Introduction to Normaliz 2.5},
  author={Winfried Bruns and Bogdan Ichim and Christof S{\"o}ger},
  booktitle={International Congress on Mathematical Software},
  year={2010},
  url={https://api.semanticscholar.org/CorpusID:17356981}
}

@article{PolymakeCitation2014,
  title={Computing convex hulls and counting integer points with polymake},
  author={Benjamin Assarf and Ewgenij Gawrilow and Katrin Herr and Michael Joswig and Benjamin Lorenz and Andreas Paffenholz and Thomas Rehn},
  journal={Mathematical Programming Computation},
  year={2014},
  volume={9},
  pages={1-38},
  url={https://link.springer.com/article/10.1007/s12532-016-0104-z},
    doi = {10.1007/s12532-016-0104-z}
}

@misc{curtisliu26,
      title={Integer decomposition property of three-dimensional smooth polytopes: a shorter proof}, 
      author={Juliana Curtis and Gaku Liu},
      year={2026},
      eprint={2610.17270},
      archivePrefix={arXiv},
      primaryClass={math.CO},
      url={https://arxiv.org/abs/2610.17270}, 
}

@article{CastilloLiuNillPaffenholz18,
title = {Smooth polytopes with negative Ehrhart coefficients},
journal = {Journal of Combinatorial Theory, Series A},
volume = {160},
pages = {316-331},
year = {2018},
issn = {0097-3165},
doi = {https://doi.org/10.1016/j.jcta.2018.06.014},
url = {https://www.sciencedirect.com/science/article/pii/S0097316518300943},
author = {Federico Castillo and Fu Liu and Benjamin Nill and Andreas Paffenholz}
}

@misc{michalek26,
  title={Normality of smooth lattice three-polytopes},
  author={Mateusz Micha{\l}ek},
  year={2026},
  url={https://www.math.uni-konstanz.de/~michalek/oda_normality.pdf}
}

@misc{coreypayne26,
      title={Quadratic triangulations of smooth reflexive polytopes}, 
      author={Daniel Corey and Sam Payne},
      year={2026},
      eprint={2612.09770},
      archivePrefix={arXiv},
      primaryClass={math.CO},
      url={https://arxiv.org/abs/2612.09770}, 
}

@misc{DeLoeraFerroniMoralesRambau26,
      title={There are matroid toric ideals without quadratic {Gröbner} bases}, 
      author={Jesús A. {De Loera} and Luis Ferroni and Santiago Morales and Jörg Rambau},
      year={2026},
      eprint={2606.11014},
      archivePrefix={arXiv},
      primaryClass={math.CO},
      url={https://arxiv.org/abs/2606.11014}, 
}

@misc{BackmanCheungLasonLiuMichalek26,
      title={The {Gröbner} Version of White's Conjecture is False}, 
      author={Spencer Backman and Nathan Cheung and Michał Lasoń and Gaku Liu and Mateusz Michałek},
      year={2026},
      eprint={2606.13960},
      archivePrefix={arXiv},
      primaryClass={math.CO},
      url={https://arxiv.org/abs/2606.13960}, 
}

@book{sturmfels96,
  author = {Bernd Sturmfels},
  title = {Gröbner Bases and Convex Polytopes},
  publisher = {American Mathematical Series},
  volume = {8},
  series = {University Lecture Series},
  year={1996}
}

@misc{Curtis25,
    author = {Curtis, Juliana},
    year = {2025},
    month = {9},
    EPRINTTYPE = {arxiv},
    title = {Smooth Combinatorial Cubes are IDP},
    EPRINT = {2509.02960}
}

@article{FultonSturmfels,
title = {Intersection theory on toric varieties},
journal = {Topology},
volume = {36},
number = {2},
pages = {335-353},
year = {1997},
issn = {0040-9383},
doi = {https://doi.org/10.1016/0040-9383(96)00016-X},
url = {https://www.sciencedirect.com/science/article/pii/004093839600016X},
author = {William Fulton and Bernd Sturmfels}
}

@article{plantri,
  author =	 {{Brinkmann, Gunnar and McKay, Brendan D}},
  editor =	 {{Brinkmann, G and Fowler, PW}},
  issn =	 {{0340-6253}},
  journal =	 {{MATCH-communications in cathematical and in
                  computer chemistry}},
  language =	 {{eng}},
  location =	 {{Ghent, Belgium}},
  number =	 2,
  pages =	 {{323--357}},
  title =	 {{Fast generation of planar graphs}},
  volume =	 58,
  year =	 2007,
}

@article{bruggessermani71,
  author= {H. Bruggesser and P. Mani},
  year = {1971},
  pages = {197-205},
  title = {Shellable Decompositions of Cells and Spheres},
  volume = {29},
  issue = {2},
  publisher = {Mathematica Scandinavica},
  journal = {Mathematica Scandinavica},
  doi = {},
}

@misc{gubeladze22,
      title={Bottom complexes}, 
      author={Joseph Gubeladze},
      year={2022},
      eprint={2204.09264},
      archivePrefix={arXiv},
      primaryClass={math.AC},
      url={https://arxiv.org/abs/2204.09264}, 
}

@Article{bruns97_normalpolytopestriangulations,
  author    = {Bruns, Winfried and Gubeladze, Joseph and Trung, Ngo Vi{\^e}t},
  journal   = {Journal für die reine und angewandte Mathematik (Crelles Journal)},
  title     = {Normal polytopes, triangulations, and {K}oszul algebras.},
  year      = {1997},
  month     = {apr},
  number    = {485},
  pages     = {123--160},
  volume    = {1997},
  doi       = {10.1515/crll.1997.485.123},
  publisher = {Walter de Gruyter {GmbH}},
}

@Article{piechnik04_smoothreflexive4,
  author  = {Piechnik, Lindsay},
  journal = {Undergraduate thesis, Duke University},
  title   = {Smooth reflexive 4-polytopes have quadratic triangulations},
  year    = {2004},
}

@Article{ewald93_representationhirzebruchkleinschmidt,
  author    = {Ewald, G\"unter and Schmeinck, Alexa},
  journal   = {Contributions to Algebra and Geometry},
  title     = {Representation of the Hirzebruch-Kleinschmidt varieties by quadrics},
  year      = {1993},
  number    = {2},
  pages     = {151--156},
  volume    = {34},
  publisher = {Citeseer},
}

@Article{haase09_quadraticgroebnerbases,
  author    = {Christian Haase and Andreas Paffenholz},
  journal   = {Journal of Algebraic Combinatorics},
  title     = {Quadratic {Gröbner} bases for smooth 3{\texttimes}3 transportation polytopes},
  year      = {2009},
  month     = {mar},
  number    = {4},
  pages     = {477--489},
  volume    = {30},
  doi       = {10.1007/s10801-009-0173-4},
  publisher = {Springer Science and Business Media {LLC}}
}

@Article{haase17_convexnormalpairs,
  author    = {Christian Haase and Jan Hofmann},
  journal   = {Canadian Mathematical Bulletin},
  title     = {Convex-normal (Pairs of) Polytopes},
  year      = {2017},
  month     = {sep},
  number    = {3},
  pages     = {510--521},
  volume    = {60},
  doi       = {10.4153/cmb-2016-057-0},
  publisher = {Canadian Mathematical Society}
}

@article{ferronihigashitani24,
  title={Examples and counterexamples in Ehrhart theory},
  author = {Luis Ferroni and Akihiro Higashitani},
  journal={EMS Surv. Math. Sci.},
  year={2024},
}

@misc{oda2008problems,
      title={Problems on Minkowski sums of convex lattice polytopes}, 
      author={Tadao Oda},
      year={2008},
      eprint={0812.1418},
      archivePrefix={arXiv},
      primaryClass={math.AG}
}

@Article{mfo97_9744,
  author    = {{Mathematisches Forschungsinstitut Oberwolfach}},
  journal   = {Workshop Reports},
  title     = {9744},
  year      = {1997},
  doi       = {10.14760/TB-1997-41},
  language  = {en},
  publisher = {Mathematisches Forschungsinstitut Oberwolfach},
}

@Article{ewald86_unsolvedproblemscombinatorial,
  author  = {Ewald, G\"unter},
  journal = {Abstracts of the 4th Geometry Symposium in Siegen},
  title   = {Unsolved problems in combinatorial convexity relevant for algebraic geometry},
  year    = {1986},
}

@article{morales26,
  author = {Santiago Morales},
  title = {Most (0,1)-polytopes are not normal},
  journal={arXiv},
  year={2026},
  month={9},
  url={https://arxiv.org/abs/2609.02778v1}
}

@Article{gubeladze12_convexnormalityrational,
  author    = {Joseph Gubeladze},
  journal   = {Advances in Mathematics},
  title     = {Convex normality of rational polytopes with long edges},
  year      = {2012},
  month     = {may},
  number    = {1},
  pages     = {372--389},
  volume    = {230},
  doi       = {10.1016/j.aim.2011.12.003},
  publisher = {Elsevier {BV}},
}

@Article{rocco13_polyhedraladjunctiontheory,
  author    = {Sandra {Di Rocco} and Christian Haase and Benjamin Nill and Andreas Paffenholz},
  journal   = {Algebra {\&} Number Theory},
  title     = {Polyhedral adjunction theory},
  year      = {2013},
  month     = {dec},
  number    = {10},
  pages     = {2417--2446},
  volume    = {7},
  doi       = {10.2140/ant.2013.7.2417},
  publisher = {Mathematical Sciences Publishers}
}

@article{jarvismarchalgorithm73,
title = {On the identification of the convex hull of a finite set of points in the plane},
journal = {Information Processing Letters},
volume = {2},
number = {1},
pages = {18-21},
year = {1973},
issn = {0020-0190},
doi = {https://doi.org/10.1016/0020-0190(73)90020-3},
url = {https://www.sciencedirect.com/science/article/pii/0020019073900203},
author = {R.A. Jarvis}
}

@Misc{4ti2,
  author =	 {Matthias Köppe and Peter Malkin and Matthias Walter
                  and Raymond Hemmecke and Ralf Hemmecke},
  title =	 {4ti2---A software package for algebraic, geometric
                  and combinatorial problems on linear spaces},
  note =	 {Available at \url{https://4ti2.github.io}.}
}

@misc{LattEcitation,
  author =	 {Velleda Baldoni and Nicole Berline and Jesus De
                  Loera and Brandon Dutra and Matthias Köppe and
                  Tanislav Moreinis and Gregory Pinto and Michele
                  Vergne and Jianqiu Wu},
  title =	 {A User's Guide for LattE integrale v1.7.2},
  year =	 {2013},
  note =	 {Available at
                  \url{http://www.math.ucdavis.edu/~latte/}}
}

@article{LattEMacchiato,
  author =	 {Köppe, Matthias},
  title =	 {A Primal {Barvinok} Algorithm Based on Irrational
                  Decompositions},
  journal =	 {SIAM Journal on Discrete Mathematics},
  volume =	 {21},
  number =	 {1},
  pages =	 {220-236},
  year =	 {2007},
  doi =		 {10.1137/060664768},
  URL =		 {https://doi.org/10.1137/060664768},
  eprint =	 {https://doi.org/10.1137/060664768}
}

@article{Steinitz22,
    author = {Ernst Steinitz},
    title = {{IIIAB12: Polyeder und Raumeinteilungen}},
    journal = {Encyklopädie der mathematischen Wissenschaften mit Einschluss ihrer Anwendungen},
    year = {1922},
    volume = {3},
    pages = {1-139},
}

@article{PPLconvexgeometrylibrary,
  author =	 {Bagnara, Roberto and Hill, Patricia and Zaffanella,
                  Enea},
  year =	 {2008},
  month =	 {06},
  pages =	 {3-21},
  title =	 {The {Parma Polyhedra Library}: Toward a Complete Set
                  of Numerical Abstractions for the Analysis and
                  Verification of Hardware and Software Systems},
  volume =	 {72},
  journal =	 {Science of Computer Programming},
  doi =		 {10.1016/j.scico.2007.08.001}
}

@article{BohnertSpringer24,
  author = {Martin Bohnert and Justus Springer},
  year = {2024},
  month = {10},
  title = {Classifying rational polygons with small denominator and few interior lattice points},
  journal = {arXiv preprint},
  url = {arXiv:2410.17244}
}

@phdthesis{Koelman91,
  title={The number of moduli of families of curves on toric surfaces},
  author={Robert Jan Koelman},
  school={Radboud University},
  year=1991,
  url={https://hdl.handle.net/2066/113957},
}

@article{KOLODZIEJCZYK2007,
title = {A proof of Coleman's conjecture},
journal = {Discrete Mathematics},
volume = {307},
number = {15},
pages = {1865-1872},
year = {2007},
issn = {0012-365X},
doi = {https://doi.org/10.1016/j.disc.2006.09.033},
url = {https://www.sciencedirect.com/science/article/pii/S0012365X0600759X},
author = {Krzysztof Kołodziejczyk and Daria Olszewska}
}
% \bibliographystyle{amsalpha}
% \bibliography{bibliography}
\end{document}